\documentclass[11pt,oneside]{amsart}
\usepackage[T1]{fontenc}
\usepackage{iftex}
\ifPDFTeX
\usepackage[utf8]{inputenc}
\fi
\usepackage[letterpaper,margin=3cm]{geometry}
\usepackage{amsmath,amssymb,amsthm,mathtools}
\usepackage{microtype}
\usepackage[hidelinks]{hyperref}
\usepackage{tikz}
\usetikzlibrary{calc,decorations.markings}
\usepackage{graphicx}

\numberwithin{equation}{section}
\newtheorem{thm}{Theorem}[section]
\newtheorem{prop}[thm]{Proposition}
\newtheorem{lem}[thm]{Lemma}
\newtheorem{cor}[thm]{Corollary}
\theoremstyle{definition}
\newtheorem{defn}[thm]{Definition}
\theoremstyle{remark}
\newtheorem{rem}[thm]{Remark}
\newtheorem{ex}[thm]{Example}
\newcommand{\C}{\mathbb{C}}
\newcommand{\Q}{\mathbb{Q}}
\newcommand{\R}{\mathbb{R}}
\newcommand{\Z}{\mathbb{Z}}

\newcommand{\HH}{\mathbb{H}}
\newcommand{\cE}{\mathbf{E}}
\newcommand{\cH}{\mathcal{H}}
\newcommand{\Id}{\mathrm{Id}}
\newcommand{\HS}{\mathrm{HS}}
\newcommand{\op}{\mathrm{op}}
\newcommand{\ii}{\sqrt{-1}}
\DeclareMathOperator{\End}{End}
\DeclareMathOperator{\Hom}{Hom}
\DeclareMathOperator{\rank}{rank}
\DeclareMathOperator{\tr}{tr}
\DeclareMathOperator{\dist}{dist}

\DeclareMathOperator{\ran}{ran}

\DeclareMathOperator{\Log}{Log}

\title{Towards an infinite dimensional Narasimhan-Seshadri theorem}
\author{Yucheng Liu}
\address{College of Mathematics and Statistics, Center of Mathematics, Chongqing University, Chongqing, 401331, China}
\email{noahliu@cqu.edu.cn}
\author{Biao Ma}
\address{School of Mathematical Sciences, East China Normal University, Shanghai, 200241, China}
\email{bma@math.ecnu.edu.cn}
\date{}
\begin{document}
\raggedbottom
\begin{abstract}
We prove that the stable Hilbert Bundles constructed in \cite{LiuMa} are holomorphic simple under certain Diophantine approximating conditions. Under the same conditions, we also prove uniqueness of Hermitian-Einstein metric up to homothety
of the completion of a fixed tower, and independence of normalized
subsequential limits. We prove a parity Khintchine's theorem which implies that these Diophantine approximating conditions are satisfied by almost every irrational number. For elliptic curves, we prove the holomorphic simplicity under a weaker Diophantine approximating condition by using uniform Gaussian sampling
estimates.

Via the Kobayashi-Hitchin correspondence, the corresponding projective
unitary holonomy representation is irreducible in each case above. However, on the other hand, in higher genus, we
construct Hilbert bundles with irreducible projective holonomy and
prescribed scalar curvature which are not holomorphically simple.
\end{abstract}
\maketitle

\section{Introduction}\label{sec:setup}

For any closed Riemann surface $X$ with genus $g(X)\geq 2$, Narasimhan and Seshadri proved a classical theorem In \cite{Stableandunitaryvectorbundles}, which relates stable vector bundles on $X$ to irreducible representations of certain Fuchsian groups (which are central extension of the fundamental groups of the Riemann surface and a finite cyclic group). In fact, they establish a bijection between the following two sets.\[
\begin{gathered}
\left\{\text{Isomorphic classes of Stable vector bundles on }X\text{ with rank }r\text{  degree }d,\text{ and }r,d\text{ coprime}\right\}\\[4pt]
\longleftrightarrow\\[4pt]
\left\{\text{Unitary equivalence classes of irreducible unitary admissible representations of }\widetilde{\pi_1(X)}\right\},
\end{gathered}
\] where $\widetilde{\pi_1(X)}$ is the central extension of fundamental group $\pi_1(X)$ by the finite group of $r$-th roots of unity $\mu_r$:  $$1\rightarrow \mu_r\rightarrow \widetilde{\pi_1(X)}\rightarrow \pi_1(X)\rightarrow 1,$$ whose extension class in $\frac{d}{r}\in H^2(\pi_1(X),\mu_r)\simeq \frac{1}{r}\mathbb{Z}/\mathbb{Z}$. With our sign convention, a unitary representation
$\rho:\widetilde{\pi_1(X)}\to U(r)$ is called admissible if
\[
  \rho(\zeta)=\zeta^{-1}\mathrm{Id}_{\mathbb C^r}
  \qquad\text{for every }\zeta\in\mu_r.
\]

Atiyah and Bott \cite{AtiyahBott1983} studied the Yang--Mills
equations on a compact Riemann surface and related their solutions
to representations of a central extension of the fundamental group.
Donaldson \cite{Donaldson} gave a gauge-theoretic proof of the
Narasimhan--Seshadri theorem. In differential-geometric terms, a
holomorphic vector bundle on a compact Riemann surface is polystable
if and only if it admits a Hermitian--Einstein metric. This is the
curve case of the Kobayashi--Hitchin correspondence. Donaldson
\cite{Donaldson85} proved the correspondence for complex projective
surfaces, and Uhlenbeck and Yau \cite{UhlenbeckYau86} established
it for compact K\"ahler manifolds.

Hitchin \cite{Hitchin1987} introduced the self-duality equations
for Higgs bundles on a Riemann surface. Simpson \cite{Simpson1988}
extended the Hermitian--Yang--Mills existence theorem to stable
Higgs bundles. Through the work of Corlette \cite{Corlette1988}
and Simpson \cite{Simpson1992}, harmonic metrics give the
nonabelian Hodge correspondence. On a compact Riemann surface,
it identifies polystable Higgs bundles of degree zero with
semisimple complex local systems. Higgs bundles with zero Higgs
field correspond precisely to unitary local systems, recovering
the degree-zero Narasimhan--Seshadri correspondence on stable
objects.

 Motivated by the theory of stability conditions introduced by Bridgeland in \cite{bridgeland2007stability}, we studied stable Hilbert bundles
associated with increasing sequences of stable holomorphic bundles on compact Riemann surfaces of positive genus (see \cite{LiuMa}).
The construction extends the sequences on Fargues--Fontaine curves and elliptic curves in
\cite{DuJiangLiu}; their algebraic direct limits fit the framework
of infinite-dimensional vector bundles in \cite{Drinfeld}.

Indeed, for any closed Riemann surface $X$ with genus $g(X)\geq 1$, and an irrational number $\theta$, let $\frac{p_{2i}}{q_{2i}}$ be the $2i$-th convergent of $\theta$ in the reduced form. We have following sequences of stable vector bundles \begin{equation}\label{eq:diophantine tower}
 E_0\lhook\joinrel\longrightarrow E_1
 \lhook\joinrel\longrightarrow E_2
 \lhook\joinrel\longrightarrow\cdots,
\end{equation}
where $E_i$ is a stable vector bundle with rank $q_{2i}$ and degree $p_{2i}$. The colimits of these sequences in $\mathrm{QCoh}(X)$ are simple vector bundles of infinite rank in the sense of Drinfeld (see \cite{Drinfeld}, \cite[Corollary 5.5]{DuJiangLiu}). In \cite{LiuMa}, we constructed Hermitian--Einstein metrics on these algebraic vector bundles. We refer to their fiberwise completions with respect to these metrics as stable Hilbert bundles. Intuitively, these Hilbert bundles are stable with slope equal to $\theta$, which is an irrational number. However, we did not investigate the holomorphic simplicity of the stable Hilbert bundles in \cite{LiuMa}. Note that although we do not have a working definition of stability of Hilbert bundles, we believe that whatever the notion is, the Hilbert bundles constructed in \cite{LiuMa} should be called stable. 

In this paper, we study holomorphic simplicity of these stable Hilbert
bundles. We first show that bounded holomorphic endomorphisms
are parallel, and then prove that the stable Hilbert bundles constructed in \cite{LiuMa} are holomorphically simple under a Diophantine approximation condition on $\theta$. This Diophantine approximating condition depends on $X$. And for each fixed $X$, this condition holds for Lebesgue-almost every irrational $\theta$. This proves the irreducibility
of the projective unitary holonomy under this Diophantine approximating condition. We also identify its multiplier
and the associated central extension. 

Together with \cite{LiuMa}, this work studies the following holonomy map.
\[\begin{gathered}
\left\{\text{Stable Hilbert bundles on }X\text{ with slope $\theta$}\right\}\\[4pt]
\downarrow\\[4pt]
\left\{\text{Infinite-dimensional unitary representations of }\widetilde{\pi_1(X)}\right\}, \end{gathered}\]
 where $\widetilde{\pi_1(X)}$ is the extension of fundamental group $\pi_1(X)$ by the 1-dimensional unitary group $U(1)$:  $$1\rightarrow U(1)\rightarrow \widetilde{\pi_1(X)}\rightarrow \pi_1(X)\rightarrow 1,$$ whose extension class corresponds to \(\theta\bmod\mathbb Z\) under the identification $\theta\in H^2(\pi_1(X),U(1))\simeq \mathbb{R}/\mathbb{Z}$. Here, the map is defined by parallel transport for the Chern connection. Hence, this can be viewed as a step towards an infinite-dimensional analog of the Narasimhan-Seshadri theorem.

 When $\theta$ satisfies the Diophantine approximating condition, we proved that the corresponding unitary representations are irreducible. Outside these hypotheses, we do not know whether the corresponding representations are factor representations. There are several other delicate points due to the infinite dimensionality of representations. For example, if $g(X)\geq 2$, since $\pi_1(X)$ is a quotient of $\widetilde{\pi_1(X)}$ and is not of type~I, the central extension is not of type~I either. By Glimm's theorem (see \cite[Theorem 2]{Glimm1961TypeI}, \cite[Section 2.2]{Thomas2015Descriptive}), this implies that there is no complete Borel invariant on the space of unitary equivalence classes of infinite dimensional unitary representations of $\widetilde{\pi_1(X)}$. For $g(X)\geq 2$, we also give counterexamples showing that irreducibility alone does not imply holomorphic simplicity for Hilbert bundles. The descent condition for holomorphic endomorphisms depends only
on the projective holonomy representation.
Consequently, when $g(X)\geq 2$, the irreducible representation
with the prescribed central character constructed in
Theorem~\ref{thm:counterexample} lies outside the image of the
holonomy map restricted to holomorphically simple
Hermitian--Einstein Hilbert bundles. We view this misalignment between simplicity and irreducibility as a new phenomenon of infinite dimensional representations, since operator algebra plays an important role in this picture.

Throughout this paper, we work in the following setup. Let $X$ be a connected compact Riemann surface of genus
$g\geq1$, and $\omega$ be a K\"ahler form with $\int_X\omega=1$.
We fix an increasing sequence
\begin{equation}\label{eq:tower}
 E_0\lhook\joinrel\longrightarrow E_1
 \lhook\joinrel\longrightarrow E_2
 \lhook\joinrel\longrightarrow\cdots
\end{equation}
of stable holomorphic vector bundles with proper subbundle inclusions.
The quotients are locally free and the ranks strictly increase.
Write $j_{i,n}:E_i\to E_n$ for the composite inclusions, and put
\begin{equation}\label{eq:numerical-data}
 r_i=\rank E_i,\quad d_i=\deg E_i,\quad
 \mu_i=\frac{d_i}{r_i}\nearrow\theta\in\R\setminus\Q,\quad
 \delta_i=\theta-\mu_i,\quad \Delta_i=r_i^2\delta_i.
\end{equation}
 Choose a Hermitian--Einstein metric $H_i$ on
each $E_i$, using the correspondence for stable bundles on curves
\cite{Donaldson}. Our conventions are
\begin{equation}\label{eq:CW-normalization}
 \deg E=\frac{\ii}{2\pi}\int_X\tr F_E,\qquad
 F_{H_i}=-2\pi\ii\,\mu_i\omega\Id_{E_i}.
\end{equation}

Throughout this paper, a holomorphic Hilbert bundle is understood
in the operator-norm sense: its local trivializations have a fixed
complex Hilbert space $\mathcal H$ as fiber, and their transition
functions are holomorphic maps into $\mathrm{GL}(\mathcal H)$
with its operator-norm topology.

A smooth strong Hermitian metric $H$ is a Hermitian metric which,
in every local holomorphic trivialization, is represented by a
$C^\infty$ map
\[
 G:U\longrightarrow\mathcal B(\mathcal H),
 \qquad H_z(v,w)=\langle G(z)v,w\rangle,
\]
where smoothness is with respect to the operator norm and each
$G(z)$ is positive, self-adjoint, and invertible in $\mathcal{B}(\mathcal{H})$.
Equivalently, locally on $U$, there are constants $0<c\leq C<\infty$
such that $c\,\mathrm{Id}\leq G(z)\leq C\,\mathrm{Id}$.
All Chern connections and their curvature in this paper are taken
in this operator-norm smooth category. 

\begin{defn}\label{def:terminal-completion}
A terminal Hermitian--Einstein completion consists of a smooth
strong Hermitian holomorphic Hilbert bundle $(\cE,H)$, its Chern connection
$D$, and compatible holomorphic subbundle embeddings
$I_i:E_i\to\cE$, with
\begin{equation}\label{eq:terminal-data}
 I_nj_{i,n}=I_i,\qquad
 \overline{\bigcup_i I_i(E_i)_x}=\cE_x,\qquad
 F_D=-2\pi\ii\,\theta\omega\Id_{\cE}.
\end{equation}
Set $G_i=I_i^*H$. We require that, for every fixed $i$, there are
$m_\nu\to\infty$ and positive constants $t_{i,\nu}$ such that
\begin{equation}\label{eq:terminal-convergence}
 t_{i,\nu}j_{i,m_\nu}^*H_{m_\nu}\longrightarrow G_i
 \quad\text{in }C^2.
\end{equation}
\end{defn}

This definition records the properties of the completion and the fixed-layer metrics that we use from \cite[Sections~5--8]{LiuMa}. The results below are stated
for completions satisfying these data. In the argument for arbitrary
positive genus, \eqref{eq:terminal-data} alone suffices; the
fixed-layer convergence \eqref{eq:terminal-convergence} is used
for the elliptic estimates.
The maps $I_i$ and $j_{i,n}$ are isometries for the metrics $G_i$.
Passing to a cofinal subsequence preserves the fiberwise dense union.

Let $\End_b(\cE)$ denote the Banach bundle of bounded operators,
with operator-norm holomorphicity. Its holomorphic sections are
bounded on compact $X$. Holomorphic simplicity means
$H^0(X,\End_b\cE)=\C\Id_{\cE}$.

\begin{thm}\label{thm:main}
There is a constant $\varepsilon_X>0$, depending only on the fixed
geometry of $(X,\omega)$, for which the following holds.
A terminal completion is holomorphically simple and has irreducible
projective unitary holonomy in either of these cases:
\begin{enumerate}
\item\label{item:elliptic}
$g=1$ and $\displaystyle\liminf_i\Delta_i<1$;
\item\label{item:general}
$g\geq1$ and there is a cofinal subsequence of coprime pairs
$(d_i,r_i)$ satisfying
\[
 \liminf_i\Delta_i\log(2r_i)<\varepsilon_X.
\]
\end{enumerate}
In case~\ref{item:general}, the same conclusion holds for every completion satisfying
\eqref{eq:terminal-data}.
\end{thm}

Here and below, $\log$ is the natural logarithm. The constant
$\varepsilon_X$ is uniform over the bundles, embeddings, ranks,
degrees, and slopes. There is another useful criterion for holomorphic simplicity. For $r\geq2$, put
\begin{equation}\label{eq:arithmetic-weight}
 \mathcal R_r(\theta)
 =\sum_{k=1}^{r-1}\frac1{\dist(k\theta,\Z)}.
\end{equation}

\begin{thm}\label{thm:exact}
There is $\kappa_X>0$ such that every completion satisfying
\eqref{eq:terminal-data} and
\begin{equation}\label{eq:exact-condition}
 \liminf_i r_i\delta_i\mathcal R_{r_i}(\theta)<\kappa_X
\end{equation}
is holomorphically simple and has irreducible projective unitary
holonomy. This criterion applies to arbitrary ranks and degrees.
The constants can be chosen with $\varepsilon_X=\kappa_X/4$.
\end{thm}

Write $\theta=[a_0;a_1,a_2,\ldots]$ as a continued fraction, and let $p_n/q_n=[a_0;a_1,\cdots,a_n]$ denote
its $n$-th convergent, written in lowest terms with $q_n>0$.
In the even-convergent construction, the slope of the $i$-th
layer is $\mu_i=p_{2i}/q_{2i}$. The simplicity criterion can
then be stated directly in terms of $\theta$.

\begin{cor}\label{cor:arithmetic}
Let $p_i/q_i$ be the $n$-th convergent of $\theta$ for any $i\in\mathbb{N}$. Suppose that $d_i=p_{2i}$ and $r_i=q_{2i}$.
Every terminal completion is simple if
\[
 \liminf_i q_{2i}^2\left(\theta-\frac{p_{2i}}{q_{2i}}\right)<1
 \quad(g=1),
\]
or if
\[
 \liminf_i q_{2i}^2\log(2q_{2i})
       \left(\theta-\frac{p_{2i}}{q_{2i}}\right)<\varepsilon_X
 \quad(g\geq1).
\]
On an elliptic curve, simplicity holds for every irrational slope with bounded partial quotients. On each fixed compact Riemann surface of positive genus, it holds for Lebesgue-almost every irrational slope.
\end{cor}

The same arithmetic estimate also controls the dependence of the
completion on the choice of a convergent subsequence. The following
result compares completions of the fixed embedded tower
\eqref{eq:tower}, including its specified inclusion maps.

\begin{thm}
\label{thm:completion-uniqueness}
Assume \eqref{eq:exact-condition}, and let
$(\cE^{(a)},H^{(a)},D^{(a)},I_i^{(a)})$, $a=1,2$, be two
completions satisfying \eqref{eq:terminal-data} for the same tower.
There is a unique bounded bundle isomorphism
$T:\cE^{(1)}\to\cE^{(2)}$ such that
\[
 TI_i^{(1)}=I_i^{(2)}\qquad\text{for every }i.
\]
It is parallel and satisfies $T^*H^{(2)}=cH^{(1)}$ for one
constant $c>0$. In every fiber, the identity on the common
algebraic direct limit is closable and its closure is $T$.
If both induced metrics have the same determinant normalization
on a fixed nonzero layer at a fixed point, then $c=1$.
\end{thm}

In particular, under the logarithmic hypothesis of
Theorem~\ref{thm:main}, case~\ref{item:general}, the normalized completion of a fixed tower constructed in \cite[Sections~4 and~5]{LiuMa} is independent of the
subsequence used to construct it. This applies to
Lebesgue-almost every irrational slope in the even-convergent
construction. As regards the completion data, Theorem~\ref{thm:completion-uniqueness} requires only \eqref{eq:terminal-data}.

\subsection*{Outline of the paper} Section~\ref{sec:holonomy} constructs the projective holonomy
representation, computes its multiplier, and specifies the
central character of the extension of class $\theta\bmod\Z$.
The common energy and projection arguments are given in
Section~\ref{sec:common}. In Section~\ref{sec:elliptic}, we use
Gaussian sampling to control pullback metrics and prove the elliptic
case. Section~\ref{sec:general} proves the criterion with exact arithmetic
weights and its logarithmic consequence.
Section~\ref{sec:uniqueness} proves uniqueness for a fixed tower
by excluding a dense diagonal graph and establishing closability
of the canonical comparison map.
Section~\ref{sec:arithmetic} gives the continued-fraction consequences
and the parity version of Khintchine's theorem.
Section~\ref{sec:counterexample} gives the counterexample
and explains the role of the finite-layer parallelism argument.

\subsection*{Acknowledgments.} The research direction and initial mathematical framework were developed by the authors. The authors acknowledge the use of AI tools for exploratory discussions and language refinement during the preparation of this work. More specifically, the proofs of holomorphic simplicity under certain Diophantine approximation conditions and the counterexample in Section \ref{sec:counterexample} were obtained through discussions with ChatGPT. All mathematical statements, proofs, and references were independently checked, revised, and finalized by the authors, who take full responsibility for the content of the paper.

\section{Projective holonomy and central extensions}\label{sec:holonomy}
In this section, we investigate the relation between the curvature, the multiplier,
and the central extension. This also specifies the sign convention
used in the counterexample in Section~\ref{sec:counterexample}.
Throughout this section, $\Gamma=\pi_1(X,x_0)$ and
$p:\widetilde X\to X$ is the universal covering. We let $\Gamma$ act on $\widetilde X$ on the left by deck
transformations. 

Since $\widetilde X$ is contractible, the pullback of any holomorphic
Hilbert bundle on $X$ is topologically trivial. Since $\widetilde X$
is Stein, Bungart's theorem \cite[Theorem~8.1]{Bungart1968} implies
that the pullback is holomorphically trivial. In a holomorphic trivialization of a pullback
bundle over $\widetilde X$ with model fiber $\mathcal H$, write
$j_\gamma:\widetilde X\to\mathrm{GL}(\mathcal H)$ for the factor
of automorphy associated with $\gamma\in\Gamma$. For
$z\in\widetilde X$, $v\in\mathcal H$, and $\gamma,\delta\in\Gamma$,
our convention is
\begin{equation}\label{eq:automorphy-convention}
 (z,v)\sim(\gamma z,j_\gamma(z)v),\qquad
 j_\gamma(\delta z)j_\delta(z)=j_{\gamma\delta}(z).
\end{equation}
Projective monodromy in this convention will be called projective
holonomy. Its unitary representatives and the parallel transports
around based loops have the same invariant closed subspaces and
the same commutant. The convention is relevant to the sign of the
multiplier, but not to irreducibility.

Here $H^2(X;U(1))$ means singular cohomology with constant
coefficients, not cohomology of the sheaf of smooth circle-valued
functions. Since $g\geq1$, $\widetilde X$ is contractible and $X$
is a $K(\Gamma,1)$. The universal coefficient theorem gives
\begin{equation}\label{eq:circle-cohomology}
 H^2(\Gamma;U(1))\simeq H^2(X;U(1))
 \xrightarrow{\ \langle\,\cdot\,,[X]\rangle\ } U(1),
\end{equation}
because $H_1(X;\Z)$ is free and $H_2(X;\Z)=\Z[X]$.
We identify $\R/\Z$ with $U(1)$ by $t\mapsto e^{2\pi\ii t}$.
Thus a real slope determines a cohomology class only modulo
$\Z$. We use the usual classification of central extensions by
second group cohomology; see \cite[Chapter~IV]{Brown}.

Choose a holomorphic line bundle $L$ of degree one and a Hermitian
metric with curvature $-2\pi\ii\,\omega$. Such a metric is obtained
from any metric on $L$ by solving the scalar Poisson equation.
The pullback $p^*L$ has a global holomorphic frame, since
$\widetilde X$ is a contractible Stein manifold ($\mathbb{C}$ or the open unit disc $\mathbb{D}$). Write $h$ for its metric
function and $\ell_\gamma$ for its factors of automorphy. Then
\begin{equation}\label{eq:line-automorphy}
 h(\gamma z)|\ell_\gamma(z)|^2=h(z),\qquad
 \bar\partial\partial\log h=-2\pi\ii\,p^*\omega.
\end{equation}
Choose holomorphic logarithms $\lambda_\gamma$ of
$\ell_\gamma$, with $\lambda_1=0$. The function
\begin{equation}\label{eq:integral-cocycle}
 \nu(\gamma,\delta)=\frac{1}{2\pi\ii}
 \bigl(\lambda_\gamma(\delta z)+\lambda_\delta(z)
                   -\lambda_{\gamma\delta}(z)\bigr)
\end{equation}
is constant and integer-valued. Associativity of the factors of
automorphy gives the normalized cocycle identity for $\nu$.
The exponential-sequence description of the first Chern class
identifies $[\nu]$ with $c_1(L)$: the logarithmic discrepancies
on overlaps give precisely the integer cocycle defining this
class. In particular,
\begin{equation}\label{eq:integral-cocycle-class}
 \langle[\nu],[X]\rangle=\deg L=1.
\end{equation}

\begin{prop}\label{prop:multiplier}
Let $(\mathcal V,H_{\mathcal V},D_{\mathcal V})$ be a smooth
Hermitian holomorphic Hilbert bundle with
$F_{D_{\mathcal V}}=-2\pi\ii\,\alpha\omega\Id$,
where $\alpha\in\R$. There is a holomorphic trivialization of
$p^*\mathcal V$. In this trivialization, for $z\in\widetilde X$ and
$v,w\in\mathcal H$, we have
\begin{equation}\label{eq:scalar-cover-model}
\begin{aligned}
 (p^*H_{\mathcal V})_z(v,w)
   &=h(z)^\alpha\langle v,w\rangle_{\mathcal H},\\
 p^*D_{\mathcal V}
   &=d+\alpha\,\partial\log h\,\Id,\\
 j_\gamma(z)
   &=e^{\alpha\lambda_\gamma(z)}U_\gamma.
\end{aligned}
\end{equation}
where the $U_\gamma$ are constant unitary operators and
\begin{equation}\label{eq:projective-multiplier}
 U_\gamma U_\delta
   =m_\alpha(\gamma,\delta)U_{\gamma\delta},\qquad
 m_\alpha(\gamma,\delta)
   =e^{-2\pi\ii\alpha\nu(\gamma,\delta)}.
\end{equation}
Consequently $\varrho(\gamma)=[U_\gamma]$ is a projective unitary
representation and
\begin{equation}\label{eq:multiplier-class}
 \langle[m_\alpha],[X]\rangle=e^{-2\pi\ii\alpha}.
\end{equation}
Conversely, any unitary operators satisfying
\eqref{eq:projective-multiplier} define through
\eqref{eq:scalar-cover-model} a Hermitian holomorphic Hilbert
bundle with the stated curvature.
\end{prop}
\begin{proof}
On $p^*\mathcal V$, replace the metric by
$H^0=h^{-\alpha}p^*H_{\mathcal V}$. Its Chern connection is
\[
 D^0=p^*D_{\mathcal V}-\alpha\partial\log h\,\Id,
 \qquad F_{D^0}=0.
\]
It is a unitary flat connection for $H^0$. Since $\widetilde X$
is simply connected, its parallel transports give a global
$H^0$-orthonormal frame. This frame is holomorphic because
$(D^0)''=(p^*D_{\mathcal V})''$. The first two formulas in
\eqref{eq:scalar-cover-model} follow.

Let $j_\gamma(z)$ denote the factor of automorphy in this frame,
and write $p^*D_{\mathcal V}=d+A$, where
$A=\alpha\,\partial\log h\,\Id$.
Since $p\circ\gamma=p$, the deck action preserves the pullback
connection. In this frame, this means that
\[
 (d+\gamma^*A)(j_\gamma s)=j_\gamma(d+A)s
\]
for every local section $s$. Expanding by the Leibniz rule and
using that $A$ is scalar, we obtain
\[
 dj_\gamma\,j_\gamma^{-1}
 =j_\gamma A j_\gamma^{-1}-\gamma^*A
 =\alpha\bigl(\partial\log h-\gamma^*\partial\log h\bigr)\Id.
\]
Taking $\partial$ of the logarithm of
$h(\gamma z)|\ell_\gamma(z)|^2=h(z)$ and using
$\ell_\gamma=e^{\lambda_\gamma}$ gives
$\partial\log h-\gamma^*\partial\log h=d\lambda_\gamma$. Hence, we get $$dj_\gamma\,j_\gamma^{-1}
 =\alpha d\lambda_{\gamma} \Id$$

Thus $j_\gamma=e^{\alpha\lambda_\gamma}U_\gamma$ for a
constant operator $U_\gamma$. Metric invariance and
\eqref{eq:line-automorphy} show that $U_\gamma$ is unitary.
Substituting in \eqref{eq:automorphy-convention} proves
\eqref{eq:projective-multiplier}. Equations
\eqref{eq:integral-cocycle-class} and
\eqref{eq:circle-cohomology} give \eqref{eq:multiplier-class}.
Changing the logarithms changes $m_\alpha$ by a coboundary.

The projectivized connection is flat because its curvature is
the image of the scalar $F_{D_{\mathcal V}}$ in the quotient
by scalar operators. In the frame just constructed its local
connection form vanishes projectively. Since $j_\gamma(z)=e^{\alpha\lambda_\gamma(z)}U_\gamma$,
the induced transition map on the projective fiber is
$[v]\mapsto[j_\gamma(z)v]=[U_\gamma v]$. More explicitly, a based loop whose
lift joins $z_0$ to $\gamma z_0$ has transport equal, after endpoint
identification, to a scalar multiple of $U_\gamma^{-1}$.
Thus this monodromy convention has exactly the invariant
subspaces and commutant of parallel transport.

For the converse, start with unitary operators $U_\gamma$ satisfying
\eqref{eq:projective-multiplier}, and define
$j_\gamma(z)=e^{\alpha\lambda_\gamma(z)}U_\gamma$.
By \eqref{eq:integral-cocycle}, the exponential factors satisfy
\[
  e^{\alpha\lambda_\gamma(\delta z)}e^{\alpha\lambda_\delta(z)}
  = m_\alpha(\gamma,\delta)^{-1}
    e^{\alpha\lambda_{\gamma\delta}(z)}.
\]
Since $U_\gamma U_\delta=m_\alpha(\gamma,\delta)U_{\gamma\delta}$,
the two scalar factors cancel in the product
$j_\gamma(\delta z)j_\delta(z)$. Thus
\[
  j_\gamma(\delta z)j_\delta(z)=j_{\gamma\delta}(z),
\]
so the $j_\gamma$ define factors of automorphy for a holomorphic
Hilbert bundle on $X$. The resulting $j_\gamma$
satisfy \eqref{eq:automorphy-convention}; the metric and connection
descend by \eqref{eq:line-automorphy}. Direct differentiation
gives the required curvature. All local connection forms are
bounded-operator-valued, and all holomorphic transition functions
are holomorphic in operator norm.
\end{proof}

\begin{prop}\label{prop:central-extension}
For $\alpha\in\R$, put
$c_\alpha(\gamma,\delta)=e^{2\pi\ii\alpha\nu(\gamma,\delta)}$.
The group
\begin{equation}\label{eq:central-extension-law}
 \Gamma_\alpha=U(1)\times\Gamma \text{ as a set, and }
 (z,\gamma)(w,\delta)
   =\bigl(zwc_\alpha(\gamma,\delta),\gamma\delta\bigr)
\end{equation}
is a central extension
\begin{equation}\label{eq:central-extension}
 1\longrightarrow U(1)\longrightarrow\Gamma_\alpha
   \longrightarrow\Gamma\longrightarrow1
\end{equation}
of class $[c_\alpha]=\alpha\bmod\Z$ under
\eqref{eq:circle-cohomology}. The formula
\begin{equation}\label{eq:extension-representation}
 \widehat\varrho_\alpha(z,\gamma)=z^{-1}U_\gamma
\end{equation}
defines a unitary representation of $\Gamma_\alpha$.
It is irreducible if and only if $\varrho$ is irreducible.
In particular, under either hypothesis of Theorem~\ref{thm:main}
or the hypothesis of Theorem~\ref{thm:exact}, the terminal
completion gives an irreducible unitary representation of the
central extension of class $\theta\bmod\Z$.
\end{prop}
\begin{proof}
The cocycle identity proves associativity of
\eqref{eq:central-extension-law}. The subgroup
$\{(z,1):z\in U(1)\}$ is central, and the quotient is $\Gamma$.
The class is $\alpha\bmod\Z$ by
\eqref{eq:integral-cocycle-class}. Since $m_\alpha=c_\alpha^{-1}$,
\[
 (z^{-1}U_\gamma)(w^{-1}U_\delta)
 =(zwc_\alpha(\gamma,\delta))^{-1}U_{\gamma\delta}.
\]
Thus $\widehat\varrho_\alpha:\Gamma_\alpha\to U(\mathcal H)$
is a group homomorphism. Give $\Gamma$ the
discrete topology and each circle component of $\Gamma_\alpha$
its usual topology; the representation is continuous in operator
norm. The center acts by scalar operators, so its closed invariant
subspaces are exactly those of the $U_\gamma$.
The last assertion follows from the irreducibility proved in
Sections~\ref{sec:elliptic} and~\ref{sec:general}, together with
Lemma~\ref{lem:parallel-simplicity} below.
\end{proof}

\begin{rem}[The sign and the central character]\label{rem:central-sign}
With the curvature and automorphy conventions of this paper, the
multiplier itself has class $-\alpha\bmod\Z$, whereas
\eqref{eq:central-extension} has class $\alpha\bmod\Z$ and its
central circle acts by $z\mapsto z^{-1}\Id$. Equivalently, the
extension formed with $m_\alpha$ has class $-\alpha\bmod\Z$
and acts by $(z,\gamma)\mapsto zU_\gamma$, with central character
$z\mapsto z\Id$. These describe the same projective operators
after reversing the identification of the central circle.
For oriented surface generators with
$\prod_{j=1}^g[a_j,b_j]=1$, where $[A,B]=ABA^{-1}B^{-1}$,
the cocycle condition gives
\begin{equation}\label{eq:surface-commutator}
 \prod_{j=1}^g[U_{a_j},U_{b_j}]
       =e^{-2\pi\ii\alpha}\Id.
\end{equation}

Indeed, the product of the lifted relations evaluates the
multiplier on the fundamental class. In genus one this is
$U_aU_b=e^{-2\pi\ii\alpha}U_bU_a$, in agreement with
\eqref{eq:factor-one}--\eqref{eq:factor-tau}.
The extension remembers $\alpha$ modulo $\Z$; the curvature
remembers the chosen real lift. Tensoring by $L^{\otimes k}$
changes the lift to $\alpha+k$ and leaves the projective
representation and multiplier class unchanged.
\end{rem}

\begin{prop}
\label{prop:commutant}
In the notation of Proposition~\ref{prop:multiplier}, the algebra
of bounded parallel endomorphisms is naturally
\begin{equation}\label{eq:commutant}
 \{T\in\mathcal B(\cH):TU_\gamma=U_\gamma T
                         \text{ for every }\gamma\in\Gamma\},
\end{equation}
where $\cH$ is a fiber. The following conditions are equivalent:
the projective holonomy is irreducible; the only parallel
orthogonal projections are $0$ and $\Id$; and the algebra
\eqref{eq:commutant} is $\C\Id$.
\end{prop}
\begin{proof}
The scalar connection in \eqref{eq:scalar-cover-model} induces
$d$ on the endomorphism bundle. Parallel sections are therefore
constant operators satisfying the descent condition
$T=U_\gamma TU_\gamma^{-1}$.
A closed invariant subspace for all $U_\gamma$ is reducing:
the inverses are scalar multiples of $U_{\gamma^{-1}}$.
Its orthogonal projection thus belongs to the commutant.
Conversely, a commuting projection defines such a subspace.
Finally, the commutant is closed under adjoints. The spectral
projections of any self-adjoint element still commute with every
$U_\gamma$. The spectral theorem \cite[Chapter~VII]{ReedSimon}
therefore shows that absence of nontrivial projections forces
every self-adjoint element, and hence every element, to be scalar.
\end{proof}

\begin{prop}
\label{prop:elliptic-parallel}
If $g=1$, every bounded holomorphic endomorphism of a Hermitian
holomorphic Hilbert bundle with scalar curvature
$-2\pi\ii\alpha\omega\Id$ is parallel. Such a bundle is
holomorphically simple if and only if its projective unitary
holonomy is irreducible.
\end{prop}
\begin{proof}
In the trivialization frame \eqref{eq:scalar-cover-model}, an endomorphism is
an operator-norm holomorphic map
$\Phi:\C\to\mathcal B(\cH)$ satisfying
\begin{equation}\label{eq:endomorphism-equivariance}
 \Phi(\gamma z)=U_\gamma\Phi(z)U_\gamma^{-1}.
\end{equation}
The norm is $\Gamma$-invariant because the $U_\gamma$ are
unitary. Compactness of $X$ makes $\Phi$ bounded on $\C$.
Every scalar matrix coefficient is a bounded entire function,
so Liouville's theorem makes $\Phi$ constant. The induced
endomorphism connection is $d$, hence the section is parallel.
Proposition~\ref{prop:commutant} proves the last assertion.
\end{proof}

\section{Energy, parallelism, and projection compressions}
\label{sec:common}
All Hilbert--Schmidt norms below are \emph{unnormalized}. In particular,
$\|A\|_{L^2,\HS}^2=\int_X\tr(A^*A)\omega$ whenever $A$ is
Hilbert--Schmidt. Write $Q_i=I_iI_i^*$ for the orthogonal projection onto
$I_i(E_i)$, where the adjoint uses $G_i$ and $H$.
Let $\beta_i\in\Omega^{1,0}\Hom(E_i,I_i(E_i)^\perp)$ be the second
fundamental form and $\eta_i=-\beta_i^*$.

\begin{lem}[Chern--Weil energy]\label{lem:energy}
For every $i$,
\begin{equation}\label{eq:energy}
 \|D'Q_i\|_{L^2,\HS}^2
 =\|\beta_i\|_{L^2,\HS}^2
 =\|\eta_i\|_{L^2,\HS}^2=2\pi r_i\delta_i,
 \qquad \|DQ_i\|_{L^2,\HS}^2=4\pi r_i\delta_i.
\end{equation}
\end{lem}
\begin{proof}
Let $D_{G_i}$ denote the Chern connection of $(E_i,G_i)$,
where $G_i=I_i^*H$ is the induced metric, and let $F_{G_i}$
denote its curvature. Identifying $E_i$ with $I_i(E_i)$,
we have, in the orthogonal splitting determined by $Q_i$,
\[
 D=\begin{pmatrix}D_{G_i}&-\beta_i^*\\
                  \beta_i&D_{i,\perp}\end{pmatrix},
 \qquad F_{G_i}=Q_iF_DQ_i+\beta_i^*\wedge\beta_i.
\]
This is the Gauss--Codazzi formula
\cite[Section~1.6, equation~(1.6.12)]{Kobayashi}.
Taking $\ii\Lambda_\omega$, tracing over $E_i$, and integrating gives
$2\pi d_i=2\pi\theta r_i-\|\beta_i\|_2^2$.
The $(1,0)$ and $(0,1)$ blocks of $DQ_i$ have equal norm and are
orthogonal. This proves \eqref{eq:energy}. Every trace is taken on a finite-rank
bundle.
\end{proof}

\begin{prop}\label{prop:parallel}
If $g=1$ or $\liminf_i r_i\delta_i=0$, every
$T\in H^0(X,\End_b\cE)$ satisfies $DT=0$.
In particular, parallelism holds under either hypothesis of
Theorem~\ref{thm:main}. For the continue-fraction construction,
it holds for every irrational slope in every positive genus.
\end{prop}
\begin{proof}
For $g=1$, this is Proposition~\ref{prop:elliptic-parallel}.
For arbitrary genus, choose a
cofinal subsequence with $r_i\delta_i\to0$.
The endomorphism connection is flat because its curvature is
$A\mapsto[F_D,A]=0$. The local K\"ahler identity, or its scalar
matrix-coefficient form in a flat trivialization, gives
$(D')^*D'T=0$ when $D''T=0$.

Put $X_i=(D'T)Q_i$ and $Y_i=T(D'Q_i)$.
Holomorphicity of $E_i$ implies $(D''Q_i)Q_i=0$; taking adjoints and
differentiating $Q_i^2=Q_i$ gives
$Q_iD'Q_i=0$ and $D'Q_i=(D'Q_i)Q_i$.
Thus \[
X_iQ_i=(D'T)Q_i^2=X_i,\qquad
Y_iQ_i=T(D'Q_i)Q_i=Y_i.
\] and both are Hilbert--Schmidt.
Testing the equation $(D')^*D'T=0$ against the finite-rank section
$TQ_i$ and integrating by parts on the closed surface $X$, we obtain
\[
 0=\int_X\tr\!\left(\bigl((D')^*D'T\bigr)^*TQ_i\right)\omega
  =\int_X\tr\!\left((D'T)^*D'(TQ_i)\right)\omega.
\]
Here the form indices are contracted using the K\"ahler metric.
By the Leibniz rule, $D'(TQ_i)=X_i+Y_i$. For $Z=X_i$ or $Z=Y_i$,
the identity $Z=ZQ_i$ and cyclicity of the trace give
\[
 \tr\!\left((D'T)^*Z\right)
 =\tr\!\left(Q_i(D'T)^*Z\right)
 =\tr(X_i^*Z).
\]
All these trace pairings involve a finite-rank factor. We thus obtain
\[
 0=\|X_i\|_{L^2,\HS}^2+\langle X_i,Y_i\rangle_{L^2,\HS}.
\]
Taking real parts and applying Cauchy--Schwarz yields
\[
 \|X_i\|_{L^2,\HS}^2
 =-\operatorname{Re}\langle X_i,Y_i\rangle_{L^2,\HS}
 \leq \|X_i\|_{L^2,\HS}\|Y_i\|_{L^2,\HS},
\]
so $\|X_i\|_{L^2,\HS}\leq\|Y_i\|_{L^2,\HS}$. Substituting the
definitions of $X_i$ and $Y_i$, we conclude that
\begin{equation}\label{eq:parallel-estimate}
 \|(D'T)Q_i\|_{L^2,\HS}
 \leq \|T(D'Q_i)\|_{L^2,\HS}
 \leq \|T\|_{L^\infty,\op}\,\|D'Q_i\|_{L^2,\HS}
 \longrightarrow 0,
\end{equation}
where the convergence follows from \eqref{eq:energy} and
$r_i\delta_i\to0$ along the chosen subsequence.
For fixed $j$ and $i\geq j$, $Q_iQ_j=Q_j$, so
\eqref{eq:parallel-estimate} implies $(D'T)Q_j=0$.
Smoothness, fiberwise density, and boundedness of $D'T$ give $D'T=0$.
Together with $D''T=0$, this proves parallelism.
For the continue-fraction construction, $r_i\delta_i<1/q_{2i+1}\to0$ implies the assumption.
\end{proof}

We now use the projective holonomy and its commutant described
in Section~\ref{sec:holonomy}. 

\begin{lem}\label{lem:parallel-simplicity}
Suppose all bounded holomorphic endomorphisms are parallel.
If the only parallel orthogonal projections are $0$ and $\Id$, then
$H^0(X,\End_b\cE)=\C\Id$, and the projective unitary
holonomy is irreducible.
\end{lem}
\begin{proof}
By Proposition~\ref{prop:commutant}, the hypothesis on parallel
projections is equivalent to irreducibility and says that the
parallel endomorphism algebra is $\C\Id$. The additional
parallelism assumption identifies this algebra with
$H^0(X,\End_b\cE)$. Thus both conclusions follow.
\end{proof}
\begin{lem}\label{lem:endpoints}
Let $P$ be a nontrivial parallel orthogonal projection of $\cE$.
Put $C_i=I_i^*PI_i$. In each fiber,
\begin{equation}\label{eq:endpoints}
 \lambda_{\min}(C_i)\downarrow0,\qquad
 \lambda_{\max}(C_i)\uparrow1.
\end{equation}
Consequently, for any sequence of real or complex numbers $a_i$,
\begin{equation}\label{eq:half}
 \liminf_i\|C_i-a_i\Id_{E_i}\|_{L^2,\op;G_i}\geq\frac12.
\end{equation}
\end{lem}
\begin{proof}
Both $\ran P_x$ and $\ker P_x$ are nonzero at every point,
because $P$ is parallel and $X$ is connected.
The Rayleigh quotient of $C_i$ on $E_{i,x}$ is the Rayleigh
quotient of $P_x$ restricted to $I_i(E_i)_x$. Approximating a unit vector
in $\ker P_x$ and one in $\ran P_x$ proves \eqref{eq:endpoints}. Indeed, since the subspaces $I_i(E_i)_x$ are nested, the minimum of the
Rayleigh quotient is nonincreasing in $i$, and its maximum is
nondecreasing. Since their union is dense, unit vectors in these
subspaces can approximate unit vectors in $\ker P_x$ and
$\ran P_x$, so the respective limits are $0$ and $1$.

At each point,
\[
 \|C_i-a_i\Id\|_{\op}
 \geq\frac{\lambda_{\max}(C_i)-\lambda_{\min}(C_i)}2.
\]
The spectral diameter of $C_i(x)$ is bounded by one and tends pointwise to one.
Dominated convergence and $\int_X\omega=1$ prove \eqref{eq:half}.
\end{proof}

\begin{cor}\label{cor:bounded-compressions}
Let $P\ne0$ be a parallel orthogonal projection. If, along a cofinal
subsequence, the compressions $I_i^*PI_i$ are positive definite and
their condition numbers $\frac{\lambda_{max}((C_i)_x)}{\lambda_{min}((C_i)_x)}$ are bounded independently of $i$, then
$P=\Id$.
\end{cor}
\begin{proof}
Otherwise Lemma~\ref{lem:endpoints} gives
$\lambda_{\min}(I_i^*PI_i)\to0$ and
$\lambda_{\max}(I_i^*PI_i)\to1$ in every fiber, contradicting
the bound on their ratio.
\end{proof}

\section{Elliptic curves}\label{sec:elliptic}
In this section, we prove case~\ref{item:elliptic} of
Theorem~\ref{thm:main}. Write $X=X_\tau=\C/(\Z+\tau\Z)$,
where $\tau\in\HH$. We may use the flat form
$\omega_0=\ii\,dz\wedge d\bar z/(2\operatorname{Im}\tau)$.
Indeed, choose a real smooth function $\varphi$ with
$\bar\partial\partial\varphi=-2\pi\ii(\omega_0-\omega)$.
Replacing $H_i$ by $e^{\mu_i\varphi}H_i$ and $H$ by
$e^{\theta\varphi}H$ changes their curvature to the same formulas with
$\omega_0$ in place of $\omega$. It preserves the holomorphic bundles,
all approximation conditions, and \eqref{eq:terminal-convergence}, since
$\mu_{m_\nu}\to\theta$. We henceforth write $\omega=\omega_0$.

We first prove a uniform estimate for holomorphic maps between finite-rank
stable bundles. We then pass to the terminal metrics and show that the compressions
of any nonzero parallel orthogonal projection have uniformly bounded
condition numbers along a cofinal subsequence.
Corollary~\ref{cor:bounded-compressions} then shows that the
projection is the identity. The explicit automorphy models below are equipped
with their projectively flat Hermitian--Einstein metrics, which we call
Kobayashi metrics; see also \cite[Section~4.7]{Kobayashi}.

\subsection{Kobayashi models}

For $p/q\in\Q$ written in lowest terms, with $q>0$, let \(\zeta_q=e^{2\pi\ii /q}\) and define unitary
matrices on the standard basis of \(\C^q\) by
\[
 U_{p,q}e_\beta=\zeta_q^{p\beta}e_\beta,
 \qquad
 V_qe_\beta=e_{\beta-1}.
\]
Thus \(V_qU_{p,q}=\zeta_q^pU_{p,q}V_q\).  The factors of automorphy
\begin{align}
 j_{p,q}(1,z)&=U_{p,q},\label{eq:factor-one}\\
 j_{p,q}(\tau,z)&=
 \exp\left[-\frac{2\pi\ii p}{q}\left(z+\frac\tau2\right)\right]V_q
 \label{eq:factor-tau}
\end{align}
define a holomorphic bundle \(S_{p,q}\) on \(X_\tau\).

Write \(z=x+\tau y\), with \(x,y\in\R\).

\begin{defn}[Kobayashi metric]\label{def:Kobayashi-metric}
The normalized Kobayashi metric on \(S_{p,q}\) is
\begin{equation}\label{eq:Kobayashi-metric}
 H_{p,q}(z)=
 \exp\left(-\frac{2\pi p\operatorname{Im}\tau}{q}y^2\right)\Id_q.
\end{equation}
A positive constant multiple of this metric will also be called a Kobayashi
metric.
\end{defn}

\begin{prop}\label{prop:Kobayashi-basic}
The metric \eqref{eq:Kobayashi-metric} descends through
\eqref{eq:factor-one}--\eqref{eq:factor-tau}, and
\[
 F_{H_{p,q}}
 =\frac{\pi p}{q\operatorname{Im}\tau}
   \,dz\wedge d\bar z\,\Id_q.
\]
Consequently \(S_{p,q}\) is a stable bundle of rank \(q\), degree \(p\),
and slope \(p/q\), and \(H_{p,q}\) is projectively flat and
Hermitian--Einstein.
\end{prop}

\begin{proof}
Since $H_{p,q}$ is scalar and $U_{p,q}$ is unitary, the metric
is invariant under the factor of automorphy for $z\mapsto z+1$.
For $z\mapsto z+\tau$, the coordinate $y$ changes to $y+1$,
and the unitarity of $V_q$ reduces metric invariance to the
following scalar identity
\[
 H_{p,q}(y+1)
 \left|\exp\left[-\frac{2\pi\ii p}{q}
             \left(z+\frac\tau2\right)\right]\right|^2
 =H_{p,q}(y).
\] Direct differentiation gives the displayed curvature, and
its trace has degree \(p\) under \eqref{eq:CW-normalization}.

For stability, let \(A\subset S_{p,q}\) be a proper nonzero holomorphic
subbundle.  The traced Gauss formula gives \(\mu(A)\le p/q\).  Equality
would make \(p\rank A/q\) an integer. Hence $(p,q)=1$
forces \(q\mid\rank A\), which is impossible for a proper
subbundle.
\end{proof}

By Atiyah's classification, every stable bundle with coprime rank
\(q\) and degree \(p\) is isomorphic to
\begin{equation}\label{eq:Atiyah-twist}
 S_{p,q}\otimes L,
 \qquad L\in\operatorname{Pic}^0(X_\tau);
\end{equation}
see~\cite[Theorem~7]{Atiyah}.  A degree-zero line
bundle has a unitary flat metric, unique up to a positive scalar.  We equip
\eqref{eq:Atiyah-twist} with the tensor-product metric.  Thus every stable
bundle considered below has a distinguished projective class of Kobayashi
metrics, although no representative of its isomorphism class is fixed.

\subsection{The complete evaluation matrix}

Fix \(p/q,p'/q'\in\Q\), both written in lowest terms with \(p/q<p'/q'\), and put
\begin{equation}\label{eq:m-and-s}
 m=qp'-pq'>0,
 \qquad
 s=\frac{q'}{mq}
   =\frac{1}{q^2(p'/q'-p/q)}.
\end{equation}
In the block decomposition \eqref{eq:CRT-block} below, successive
rows correspond to samples of a periodized Gaussian at points
spaced $1/s$ apart. Thus $s$ is the sampling density.

For \(j\in\Z/m\Z\), define a \(q'\times q\) matrix by
\begin{equation}\label{eq:theta-basis}
 (\Theta_j(z))_{\gamma\beta}
 =\sum_{\substack{k\in\Z\\
        k\equiv j\ (\text{mod } m)\\
        k\equiv p(\beta-\gamma)\ (\text{mod } q)}}
 \exp\left[
   \pi\ii \tau s\left(k-\frac{m\gamma}{q'}\right)^2
  -\frac{2\pi\ii z}{q}\left(k-\frac{m\gamma}{q'}\right)
 \right].
\end{equation}
Here $0\leq\beta<q$ and $0\leq\gamma<q'$. If the two congruences on $k$ are incompatible, the sum is empty
and the corresponding entry of $\Theta_j$ is identically zero.
The series and all its derivatives converge normally on compact subsets.

\begin{lem}[Theta evaluation]\label{lem:theta-evaluation}
The matrices \(\Theta_0,\ldots,\Theta_{m-1}\) form a basis of
\[
\operatorname{Hom}(S_{p,q},S_{p',q'}).
\]
At \(z_0\in\C\), the complete evaluation map
\[
 \operatorname{Hom}(S_{p,q},S_{p',q'})
 \otimes S_{p,q}(z_0)
 \longrightarrow S_{p',q'}(z_0)
\]
has entries \((\Theta_j(z_0))_{\gamma\beta}\) in the displayed bases.
\end{lem}

\begin{proof}
A lifted Hom section satisfies
\begin{align*}
 f(z+1)&=U_{p',q'}f(z)U_{p,q}^{-1},\\
 f(z+\tau)&=
 \exp\left[-2\pi\ii \frac{m}{qq'}
       \left(z+\frac\tau2\right)\right]
 V_{q'}f(z)V_q^{-1}.
\end{align*}
We use the standard theta quasi-periodicity calculation
\cite[Chapter~I, \S1, pp.~1--2]{MumfordTataI}.
Under $z\mapsto z+1$, the congruence
$k\equiv p(\beta-\gamma)\pmod q$ gives the factor
$\zeta_{q'}^{p'\gamma}\zeta_q^{-p\beta}$.
Under $z\mapsto z+\tau$, completing the square using
$sm/q'=1/q$ gives the scalar factor in the second transformation
law and replaces $k-m\gamma/q'$ by $k-m(\gamma+1)/q'$.
Since the simultaneous shift $(\gamma,\beta)\mapsto
(\gamma+1,\beta+1)$ preserves both congruences, the resulting
entry is precisely that of $V_{q'}\Theta_j(z)V_q^{-1}$. Different values of \(j\) have disjoint
Fourier supports modulo \(m\), so the matrices are linearly independent. Each is nonzero: for a fixed
$j$, taking $\gamma=0$ and $\beta\equiv p^{-1}j\pmod q$ produces
a nonempty summation set.

The Hom bundle has degree \(m\).  Hence by Riemann--Roch and Serre duality, we have $$h^0(S_{p,q},S_{p',q'})=m+h^1(S_{p,q},S_{p',q'})=m+h^0(S_{p',q'},S_{p,q})=m,$$ where $h^0(S_{p',q'},S_{p,q})=0$ because $S_{p',q'},S_{p,q}$ are stable bundles with slopes $\frac{p'}{q'}>\frac{p}{q}$.  The theta matrices therefore form a basis.
\end{proof}

Let \(d=\gcd(m,q)\), write \(m=dm_0\), \(q=dq_0\), and put
\[
 L=\frac{mq}{d},
 \qquad
 N=\frac{q'}d.
\]
The relation \(m=qp'-pq'\) and \(\gcd(p,q)=1\) show that \(d\mid q'\),
so \(N\) is an integer and \(s=N/L\).

\begin{lem}\label{lem:CRT}
After row and column permutations, the complete evaluation matrix is the
orthogonal direct sum of \(d\) matrices with \(N\) rows and \(L\) columns.
 Each matrix is of the following form. For fixed $\rho\in\Z/d\Z$, $0\le r<N$, and $0\le k<L$, put
$t_\ell=k-m\rho/q'-r/s+\ell L$. Then
\begin{equation}\label{eq:CRT-block}
 \mathcal B_\rho(z_0)_{r,k}
 =\sum_{\ell\in\Z}
  \exp\!\left(
    \pi\ii\tau s\,t_\ell^2
    -\frac{2\pi\ii z_0}{q}\,t_\ell
  \right).
\end{equation}

\end{lem}

\begin{proof}
By the Chinese remainder theorem, the two congruences in
\eqref{eq:theta-basis} are compatible if and only if
$j\equiv p(\beta-\gamma)\pmod d$. Equivalently,
\[
  \gamma\equiv\beta-p^{-1}j\pmod d.
\]
Thus the column indexed by $(j,\beta)$ is supported on the rows
in the residue class $\beta-p^{-1}j$ modulo $d$.
This separates the rows and columns into \(d\) blocks.  In one block,
parameterize a column by \(k_0\in\Z/L\Z\) through
\[
 j\equiv k_0\pmod m,
 \qquad
 \beta\equiv p^{-1}k_0+\rho\pmod q,
\]
and write \(\gamma=\rho+d\Gamma\).  Choose \(\nu\in\Z\) with
\(m_0\nu\equiv-p\pmod{q_0}\).  The common solutions for the summation
integer are
\[
 k=k_0+m\nu\Gamma+\ell L.
\]
Since \(m_0=q_0p'-pN\), one has \(\nu N\equiv1\pmod{q_0}\).  Hence
\(h=(\nu N-1)/q_0\) is coprime to \(N\), and
\[
 k-\frac{m\gamma}{q'}
 =k_0-\frac{m\rho}{q'}+\frac{hL}{N}\Gamma+\ell L.
\]
Multiplication by \(h\) permutes \(\Z/N\Z\).  Reordering the
rows and absorbing integral multiples of \(L\) into \(\ell\) gives
\eqref{eq:CRT-block}.
\end{proof}

\subsection{Uniform Gaussian sampling}
The entries of the theta blocks in \eqref{eq:CRT-block} are
periodized Gaussian sums. We first estimate the Gaussian sampling
operator before periodization. When $s=N/L$, its kernel satisfies
$K(n+N,k+L)=K(n,k)$, and Floquet decomposition transfers the
estimate to the finite theta blocks.

For \(s>0\) and \(x,\xi\in\mathbb R\), define the operator
\[
\mathcal T_{s,x,\xi}:
\ell^2(\mathbb Z)\longrightarrow\ell^2(\mathbb Z)
\]
by
\begin{equation}\label{eq:T}
 (\mathcal T_{s,x,\xi}v)_n
 =\sum_{k\in\Z}v_k
 \exp\left(\pi\ii\tau s(k-x-n/s)^2
            -2\pi\ii\xi(k-x-n/s)\right).
\end{equation}

For each fixed \(s>0\), the Gaussian decay gives uniformly bounded
absolute row and column sums; hence the Schur test shows that
\(\mathcal T_{s,x,\xi}\) is bounded on \(\ell^2(\mathbb Z)\).
\begin{lem}\label{lem:frame}
For every $s_0>1$ there exist $0<A\le B<\infty$, depending only on
$\tau,s_0$, such that
\begin{equation}\label{eq:frame}
 A\sqrt{s}\,\|v\|_{l^2}^2
 \le \|\mathcal T_{s,x,\xi}v\|_{l^2}^2
 \le B\sqrt{s}\,\|v\|_{l^2}^2
 \qquad(s\ge s_0)
\end{equation}
for all $x,\xi$ and $v\in\ell^2(\Z)$.
\end{lem}

\begin{proof}
The factors containing $\xi$ act by diagonal unitaries on the source
and target, so we may set $\xi=0$.
Fix $s>1$ and put $g_s(t)=\exp(\pi\ii\tau s t^2)$. For
$v=(v_k)_{k\in\Z}\in\ell^2(\Z)$, consider the function
\[
 f_v(t)=\sum_{k\in\Z}v_k g_s(t-k).
\]
Since $g_s$ is even, \eqref{eq:T} gives
\[
 (\mathcal T_{s,x,0}v)_n=f_v(x+n/s).
\]
Thus $\mathcal T_{s,x,0}$ samples $f_v$ on the translated lattice
$x+s^{-1}\Z$. For fixed $s$, we seek constants $A_s,B_s>0$ such that
\[
 A_s\|v\|_{\ell^2}^2
 \le \sum_{n\in\Z}|f_v(x+n/s)|^2
 \le B_s\|v\|_{\ell^2}^2
\]
for every $v\in\ell^2(\Z)$ and every $x\in\mathbb R$, with the
same constants for all $x$.

The Janssen--Ron--Shen characterization
\cite[Theorem~2.3, equivalence of (a) and (c)]{GRS}
identifies this sampling estimate with an estimate on
$L^2(\mathbb R)$. Set
\[
 \psi_{n,\ell}(t)=e^{2\pi\ii\ell t}g_s(t-n/s),
 \qquad n,\ell\in\Z.
\]
The sampling estimate above holds with constants $A_s,B_s$ if and
only if
\[
 A_s\|F\|_{L^2}^2
 \le \sum_{n,\ell\in\Z}
       |\langle F,\psi_{n,\ell}\rangle_{L^2}|^2
 \le B_s\|F\|_{L^2}^2
 \qquad\text{for every }F\in L^2(\mathbb R).
\]
This is the frame inequality for the Gabor system
$\{\psi_{n,\ell}\}_{n,\ell\in\Z}$. In particular, its optimal
frame bounds are exactly the optimal sampling bounds uniform in $x$.

To apply the characterization, we verify that $g_s$ has stable
integer shifts, meaning that $\|f_v\|_{L^2}$ is bounded above and
below by positive multiples of $\|v\|_{\ell^2}$. By Plancherel's
theorem, it suffices that the $1$-periodic function
\[
 W_s(\eta)=\sum_{j\in\Z}|\widehat g_s(\eta+j)|^2
\]
be bounded above and bounded away from zero. The Fourier transform
of $g_s$ is a nowhere-vanishing Gaussian, and its Gaussian decay
makes the series converge uniformly on $[0,1]$. Thus $W_s$ is
continuous and strictly positive on $[0,1]$, as required.

It remains to estimate the frame bounds $A_s,B_s$ as $s$ varies. Write
$a=\operatorname{Im}\tau$ and $b=\operatorname{Re}\tau$, so that
\[
 g_s(t)=e^{-\pi as t^2}e^{\pi\ii bs t^2}.
\]
To remove the quadratic phase, apply the unitary operator
$(C_sF)(t)=e^{-\pi\ii bs t^2}F(t)$ to each member
$\psi_{n,\ell}(t)=e^{2\pi\ii\ell t}g_s(t-n/s)$ of the Gabor system.
Expanding $(t-n/s)^2$ gives
\[
 (C_s\psi_{n,\ell})(t)
 =e^{\pi\ii b n^2/s}\,
  e^{2\pi\ii(\ell-bn)t}\,e^{-\pi as(t-n/s)^2}.
\]
The first constant has modulus one and hence does not affect the
frame bounds.

Next apply the unitary dilation
\[
 (D_sF)(t)=(as)^{-1/4}F\bigl(t/\sqrt{as}\bigr).
\]
It sends the Gaussian window $e^{-\pi as t^2}$ to
$(as)^{-1/4}e^{-\pi t^2}$ and sends the translation and modulation
parameters $(n/s,\ell-bn)$ to
\[
 (u,\omega)
 =\left(\frac{\sqrt{as}\,n}{s},
         \frac{\ell-bn}{\sqrt{as}}\right).
\]
As $(n,\ell)$ ranges over $\Z^2$, these pairs form the lattice
\begin{equation}\label{eq:lattice}
 \Lambda_s=s^{-1/2}
 \begin{pmatrix}\sqrt a&0\\-b/\sqrt a&1/\sqrt a\end{pmatrix}\Z^2 .
\end{equation}
Thus the optimal frame bounds of the original system are
$(as)^{-1/2}$ times those of the standard Gaussian system
$\{e^{2\pi\ii\omega t}e^{-\pi(t-u)^2}:(u,\omega)\in\Lambda_s\}$.
The lattice $\Lambda_s$ has covolume $1/s$, as follows by taking
the determinant in \eqref{eq:lattice}. By the Gaussian density
theorem of Lyubarskii and Seip--Wallst\'en
\cite{Lyubarskii,SW}, the Gabor system generated by
$g_0(t)=e^{-\pi t^2}$ on a full-rank lattice
$\Lambda\subset\mathbb R^2$ is a frame for $L^2(\mathbb R)$ if
and only if $\operatorname{covol}(\Lambda)<1$
\cite[Theorem~A]{BGL}. Hence the system on $\Lambda_s$ has
frame bounds $0<A_s\leq B_s<\infty$ for each fixed $s>1$.

These bounds can be chosen uniformly on a compact interval
$[s_0,S]\subset(1,\infty)$.
For this uniformity we use the lattice perturbation theorem.
Write $g_0(t)=e^{-\pi t^2}$ and
$\pi(u,\omega)h(t)=e^{2\pi\ii\omega t}h(t-u)$.
Let $S_s$ be the frame operator of
$\{\pi(\lambda)g_0:\lambda\in\Lambda_s\}$, given by
\[
 S_s f=\sum_{\lambda\in\Lambda_s}
       \langle f,\pi(\lambda)g_0\rangle\,\pi(\lambda)g_0,
 \qquad f\in L^2(\mathbb R).
\] Its canonical dual
window is $\gamma_s=S_s^{-1}g_0$, so that every $F\in L^2(\mathbb R)$
can be reconstructed from its frame coefficients by
\[
 F=\sum_{\lambda\in\Lambda_s}
   \langle F,\pi(\lambda)g_0\rangle\,\pi(\lambda)\gamma_s.
\]
By \cite[Theorem~1.1 and Corollary~1.2]{FK}, $\gamma_s$ depends
continuously on $s$ in the Schwartz topology. Explicitly, as
$s\to s_*>1$, for every pair of nonnegative integers $m,k$,
\[
 \sup_{t\in\mathbb R}(1+|t|)^m
 \bigl|\partial_t^k(\gamma_s-\gamma_{s_*})(t)\bigr|\longrightarrow0.
\]

A Bessel bound for the system generated by a window $h$ on
$\Lambda_s$ is a constant $C$ such that
\[
 \sum_{\lambda\in\Lambda_s}
 |\langle F,\pi(\lambda)h\rangle|^2
 \le C\|F\|_{L^2}^2
 \qquad(F\in L^2(\mathbb R)).
\]
For $h=g_0$ and $h=\gamma_s$, one may choose $C$ uniformly for
$s$ near $s_*$. Indeed, the Schwartz seminorms of both windows
are uniformly bounded there, and the lattice points remain uniformly
separated. Thus the entries of the corresponding Gram matrices
decay rapidly in the difference of the lattice indices, uniformly
in $s$, and the Schur test gives the asserted Bessel bound. The reconstruction formula and Cauchy--Schwarz give a lower
frame bound equal to the reciprocal of a Bessel bound for a dual
window. A finite covering of $[s_0,S]$ gives uniform positive bounds.
The scalar factor above is bounded above and below on this interval.

It remains to estimate $\mathcal T=\mathcal T_{s,x,\xi}$ for large
$s$. Write $G=\sqrt{2a/s}\,\mathcal T^*\mathcal T$ and introduce
the normalized Gaussian sum
\[
 p_s(u)=\sqrt{\frac{2a}{s}}\sum_{n\in\Z}
              e^{-2\pi as(u-n/s)^2}.
\]
Poisson summation \cite[Chapter~5]{SteinShakarchi} gives
\[
 p_s(u)=\sum_{h\in\Z}e^{-\pi s h^2/(2a)}e^{2\pi\ii hsu}.
\]
The term $h=0$ equals $1$, so
\[
 |p_s(u)-1|\le e_1(s),
 \qquad e_1(s)=\sum_{h\ne0}e^{-\pi s h^2/(2a)},
\]
uniformly in $u$. Since $G_{kk}=p_s(k-x)$, this bounds the
diagonal entries of $G-\Id$.

For $k\ne\ell$, the entry $G_{k\ell}$ is the normalized inner
product of the $k$-th and $\ell$-th columns of $\mathcal T$.
By the triangle inequality,
\[
 |G_{k\ell}|
 \le \sqrt{\frac{2a}{s}}\sum_{n\in\Z}
      |\mathcal T_{nk}|\,|\mathcal T_{n\ell}|.
\] Using
\[
 (k-y)^2+(\ell-y)^2
 =2\left(\frac{k+\ell}{2}-y\right)^2+\frac{(k-\ell)^2}{2},
 \qquad y=x+n/s,
\]
we obtain
\[
 |G_{k\ell}|
 \le e^{-\pi as(k-\ell)^2/2}\,
       p_s\!\left(\frac{k+\ell}{2}-x\right)
 \le (1+e_1(s))e^{-\pi as(k-\ell)^2/2}.
\]
Summing over $\ell\ne k$ gives
\[
 \sum_{\ell\ne k}|G_{k\ell}|
 \le (1+e_1(s))e_2(s),
 \qquad e_2(s)=\sum_{h\ne0}e^{-\pi as h^2/2}.
\]
Adding the diagonal error bounds every absolute row sum of
$G-\Id$ by $e_1(s)+(1+e_1(s))e_2(s)$. Since $G-\Id$ is
self-adjoint, the same bound holds for its absolute column sums.
The Schur test therefore gives
\[
 \|G-\Id\|_{\op}\le e_1(s)+(1+e_1(s))e_2(s).
\]

Since $e_1(s),e_2(s)\to0$ as $s\to \infty$, we have
$\|G-\Id\|_{\op}\le 1/2$ for all sufficiently large $s$,
uniformly in $x$ and $\xi$. Hence
\[
 \frac12\|v\|_2^2
 \le \langle Gv,v\rangle
 = \sqrt{\frac{2a}{s}}\,\|\mathcal T v\|_2^2
 \le \frac32\|v\|_2^2.
\]
Multiplying by $\sqrt{s/(2a)}$ gives the desired large-$s$ bounds.

Together with the compact-interval estimate, this proves
\eqref{eq:frame}.
\end{proof}
\begin{lem}\label{lem:floquet}
Let $N,L$ be positive integers with $s=N/L\ge s_0>1$, and let
$x,\xi\in\mathbb R$. For each phase
$\varphi\in\mathbb R/(2\pi\Z)$, define the $N\times L$ matrix
\[
 \mathcal G_\varphi(r,k)=
 \sum_{\ell\in\Z}e^{\ii\ell\varphi}
 e^{\pi\ii\tau s(k-x-r/s+\ell L)^2
       -2\pi\ii\xi(k-x-r/s+\ell L)},
 \quad 0\le r<N,\quad 0\le k<L.
\]
Then, with the same constants as in Lemma~\ref{lem:frame},
\[
 A\sqrt{s}\,\|v\|_2^2
 \le \|\mathcal G_\varphi v\|_2^2
 \le B\sqrt{s}\,\|v\|_2^2
 \qquad\text{for every }v\in\C^L
 \text{ and every }\varphi\in\mathbb R/(2\pi\Z).
\]
\end{lem}

\begin{proof}
Write $K(n,k)$ for the matrix entries of
$\mathcal T=\mathcal T_{s,x,\xi}$. Since $N/s=L$, we have
$K(n+N,k+L)=K(n,k)$. Thus a shift by one period corresponds
to $L$ steps in the input and $N$ steps in the output.

For a positive integer $M$, group the entries of a sequence $u$
by their residue classes modulo $M$ and take the Fourier series
in the period index $j$:
\[
 (\mathcal F_Mu)(\varphi)_r
 =\sum_{j\in\Z}e^{-\ii j\varphi}u_{r+jM},
 \qquad 0\le r<M.
\]
By Parseval's identity, this defines a unitary map from
$\ell^2(\Z)$ onto $L^2([0,2\pi),\C^M;d\varphi/(2\pi))$.

To compute the transformed operator, write an input index as
$k+pL$, where $0\le k<L$. The kernel identity gives
\[
 K(r+jN,k+pL)=K(r,k+(p-j)L).
\]
Setting $\ell=p-j$, so that
$e^{-\ii j\varphi}=e^{\ii\ell\varphi}e^{-\ii p\varphi}$,
we obtain for finitely supported $u$
\begin{align*}
 (\mathcal F_N\mathcal T u)(\varphi)_r
 &=\sum_{k=0}^{L-1}
   \left(\sum_{\ell\in\Z}e^{\ii\ell\varphi}K(r,k+\ell L)\right)
   (\mathcal F_Lu)(\varphi)_k\\
 &=\bigl(\mathcal G_\varphi(\mathcal F_Lu)(\varphi)\bigr)_r.
\end{align*}
The Gaussian decay makes the series defining each matrix entry
uniformly convergent in $\varphi$. Thus $\mathcal G_\varphi$
depends continuously on $\varphi$, and the identity extends by
density to all $u\in\ell^2(\Z)$ as an identity in $L^2$.

By unitarity, the bounds of Lemma~\ref{lem:frame} therefore hold
after integration in $\varphi$. To see that they hold at every
phase, fix $v\in\C^L$. If either bound failed at some $\varphi_0$,
continuity would give an interval $I$ on which it failed for
the same $v$. Applying the integrated estimate to the function
$\varphi\mapsto\mathbf 1_I(\varphi)v$ gives a contradiction.
\end{proof}

\subsection{Degree-zero twists}

We now remove the choice of the standard representatives.  Let
\[
 E=S_{p,q}\otimes L,
 \qquad
 E'=S_{p',q'}\otimes L',
\]
where \(L,L'\in\operatorname{Pic}^0(X_\tau)\) have unitary flat metrics.
Choose real \(u,v\) such that the relative character of
\(L'\otimes L^{-1}\) is \(e^{2\pi\ii u}\) on \(1\) and \(e^{2\pi\ii v}\) on
\(\tau\).  Put
\[
 \alpha=\frac{p'}{q'}-\frac pq,
 \qquad
 w=\frac{u\tau-v}{\alpha}.
\]

\begin{lem}\label{lem:twist-invariance} Let $f_0:S_{p,q}\to S_{p',q'}$ be a holomorphic bundle map.
In the chosen trivializations over $\mathbb C$, denote its
$q'\times q$ matrix representative by $f_0(z)$. Then the formula
\begin{equation}\label{eq:twisted-section}
 f(z)=e^{2\pi\ii uz}f_0(z+w)
\end{equation}
defines a holomorphic bundle map $f:E\to E'$, and the assignment
$f_0\mapsto f$ is a linear isomorphism
\[
 \operatorname{Hom}(S_{p,q},S_{p',q'})
 \xrightarrow{\ \sim\ }
 \operatorname{Hom}(E,E').
\]
If \(\sigma_z(f)\) denotes any
singular value relative to the tensor-product Kobayashi metrics, then
\begin{equation}\label{eq:twisted-singular-value}
 \sigma_z(f)
 =\exp\left(\frac{\pi(\operatorname{Im}\tau)u^2}{\alpha}\right)
 \sigma_{z+w}(f_0).
\end{equation}
Thus twisting changes all singular values by the same positive scalar and
does not change their pointwise condition number.
\end{lem}

\begin{proof}
The standard section satisfies
\begin{align*}
 f_0(z+1)&=U_{p',q'}f_0(z)U_{p,q}^{-1},\\
 f_0(z+\tau)&=e^{-2\pi\ii \alpha(z+\tau/2)}
 V_{q'}f_0(z)V_q^{-1}.
\end{align*}
Since \(\alpha w=u\tau-v\), formula \eqref{eq:twisted-section} gives
\begin{align*}
 f(z+1)&=e^{2\pi\ii u}U_{p',q'}f(z)U_{p,q}^{-1},\\
 f(z+\tau)&=e^{2\pi\ii v}e^{-2\pi\ii \alpha(z+\tau/2)}
 V_{q'}f(z)V_q^{-1}.
\end{align*}
These are precisely the automorphy equations for the twisted Hom bundle.
The inverse construction is obtained by translating by \(-w\) and
multiplying by the inverse exponential.

The \(y\)-coordinate of \(w\) is \(u/\alpha\).  Since
\(|e^{2\pi\ii uz}|=e^{-2\pi u(\operatorname{Im}\tau)y}\), comparison of the
source-to-target metric factors at \(z\) and \(z+w\) gives
\begin{align*}
 &e^{-2\pi u(\operatorname{Im}\tau)y}
 e^{-\pi\alpha(\operatorname{Im}\tau)y^2}\\
 &\qquad=
 e^{\pi(\operatorname{Im}\tau)u^2/\alpha}
 e^{-\pi\alpha(\operatorname{Im}\tau)(y+u/\alpha)^2}.
\end{align*}
This proves \eqref{eq:twisted-singular-value}.
\end{proof}

\subsection{Uniform evaluation and terminal metrics}

\begin{prop}\label{prop:finite}
For every $s_0>1$, there is $K=K(\tau,s_0)\geq1$ with the following
property. Let $E,E'$ be two stable bundles of slopes $\mu<\mu'$ respectively,
equip them with Hermitian--Einstein metrics $H_E,H_{E'}$, and
write $q=\rank E$. If
\[
 s=\frac1{q^2(\mu'-\mu)}\geq s_0,
\]
then for every nonzero holomorphic map $f:E\to E'$, there is a constant
$d(f)>0$ such that
\begin{equation}\label{eq:finite}
 K^{-1}d(f)H_E\leq f^*H_{E'}\leq Kd(f)H_E
\end{equation}
at every point of $X_\tau$. In particular, $f$ is a subbundle
embedding. The constant $K$ depends only on $\tau$ and $s_0$ and is uniform
in the ranks, twists, and maps. The factor $d(f)$ may depend on
$f$ but is independent of the point of $X_\tau$.
\end{prop}
\begin{proof}
Equip $\operatorname{Hom}(S_{p,q},S_{p',q'})$ with the inner
product for which the theta basis is orthonormal. To estimate the
singular values of $\operatorname{ev}_{z_0}$, consider one block
$\mathcal B_\rho(z_0)$ in \eqref{eq:CRT-block}. Write
$z_0=x_0+\tau y_0$ and set
\[
 t=k-\frac{m\rho}{q'}-\frac{r}{s}+\ell L,\qquad
 \eta=\frac{y_0}{sq},\qquad \xi=\frac{x_0}{q}.
\]
Since $z_0/q=\xi+\tau s\eta$, completing the square gives
\[
 e^{\pi\ii\tau st^2-2\pi\ii(z_0/q)t}
 =c(z_0)\,e^{\pi\ii\tau s(t-\eta)^2-2\pi\ii\xi(t-\eta)},
 \qquad
 c(z_0)=e^{-\pi\ii\tau s\eta^2-2\pi\ii\xi\eta}.
\]
The scalar $c(z_0)$ is common to all entries of the block.
For the block indexed by $\rho$, set $x=m\rho/q'+\eta$. Then
\[
 t-\eta=k-x-r/s+\ell L.
\]
Comparing with the definition of $\mathcal G_\varphi$ at
$\varphi=0$, we obtain
\[
 \mathcal B_\rho(z_0)=c(z_0)\mathcal G_0(x,\xi).
\] Note that $x$ depends on $\rho$, hence $\mathcal{G}_0$ depends on $\rho$ also.  Applying Lemma~\ref{lem:floquet} with
$\varphi=0$, we obtain
\[
 A\sqrt{s}\,\|v\|_2^2
 \leq \|\mathcal G_0v\|_2^2
 \leq B\sqrt{s}\,\|v\|_2^2
 \qquad (v\in\mathbb C^L),
\]
with the same constants $A,B$ as in Lemma~\ref{lem:frame}.

It remains to account for $c(z_0)$ when measuring singular values
in the Kobayashi metrics. Put $a=\operatorname{Im}\tau$. The scalar
has modulus $|c(z_0)|=\exp(\pi a y_0^2/(sq^2))$. By
\eqref{eq:Kobayashi-metric}, passing from Euclidean to Kobayashi
norms multiplies each singular value by the ratio of the target
and source length factors,
\[
 \frac{e^{-\pi a\mu' y_0^2}}{e^{-\pi a\mu y_0^2}}
 =e^{-\pi a(\mu'-\mu)y_0^2}
 =|c(z_0)|^{-1},
\]
where the last equality uses $\mu'-\mu=1/(sq^2)$. Hence each
block has the same singular values in the Kobayashi metrics as
the corresponding $\mathcal G_0$ has in Euclidean norms. Since
the complete evaluation matrix is the orthogonal direct sum of
these blocks, its squared singular values lie between $A\sqrt{s}$
and $B\sqrt{s}$, uniformly in $z_0$.

Write $f=\sum_j c_j\Theta_j$ and set $c=(c_j)_j$. For every
$u\in E_z$, we have $\operatorname{ev}_z(c\otimes u)=f(z)u$ and
\[
 \|c\otimes u\|^2=\Bigl(\sum_j|c_j|^2\Bigr)\|u\|_{H_E}^2.
\]
Applying the evaluation estimate to $c\otimes u$ therefore gives
\[
 A\,d(f)\|u\|_{H_E}^2
 \leq \|f(z)u\|_{H_{E'}}^2
 \leq B\,d(f)\|u\|_{H_E}^2,
 \qquad d(f)=\sqrt{s}\sum_j|c_j|^2.
\]
Since this holds for every $z$ and $u$, we obtain \eqref{eq:finite}
with $K=\max\{1,A^{-1},B\}$.
Every stable bundle is a degree-zero twist of a standard model.
Lemma~\ref{lem:twist-invariance} changes all singular values by
one positive constant; absorb its square and any constant metric
rescalings into $d(f)$. This proves the assertion.
\end{proof}

For a nonnegative Hermitian form $h$ on $E_i$, define
\begin{equation}\label{eq:trace-scalar}
 c_i(h)=\frac1{r_i}\int_X\tr(H_i^{-1}h)\,\omega.
\end{equation}
It is positive when $h$ is nonzero. This normalization uses a
single constant over $X$.

\begin{prop}\label{prop:terminal-pullback}
Fix $0<\rho<1$. There is $C=C(\tau,\rho)\geq1$ such that,
whenever $\Delta_i=r_i^2(\theta-\mu_i)\leq\rho$, for every $n\geq i$, and
every $0\ne f\in H^0(X,\Hom(E_i,E_n))$, one has
\begin{equation}\label{eq:terminal-bound}
 C^{-1}c_i(f^*G_n)H_i\leq f^*G_n
       \leq Cc_i(f^*G_n)H_i.
\end{equation}
In particular,
\begin{equation}\label{eq:terminal-metric-comparison}
 C^{-1}c_i(G_i)H_i\leq G_i\leq Cc_i(G_i)H_i.
\end{equation}
The constant is independent of $i,n,f$.
\end{prop}
\begin{proof}
Fix $i$, $n\geq i$, and a nonzero holomorphic map $f:E_i\to E_n$.
By \eqref{eq:terminal-convergence} in
Definition~\ref{def:terminal-completion}, applied to the fixed layer
$E_n$, there exist a subsequence $m_\nu\to\infty$ and positive
constants $t_{n,\nu}$ such that
\[
 t_{n,\nu}j_{n,m_\nu}^*H_{m_\nu}\longrightarrow G_n
 \qquad\text{in }C^2.
\]
Pulling back by $f$ and writing $F_\nu=j_{n,m_\nu}\circ f$, we obtain
\[
 h_\nu:=t_{n,\nu}F_\nu^*H_{m_\nu}
 \longrightarrow f^*G_n
 \qquad\text{in }C^2.
\]

For the pair $(E_i,E_{m_\nu})$, the sampling rate defined in
\eqref{eq:m-and-s} is
\[
 s_\nu=\frac{1}{r_i^2(\mu_{m_\nu}-\mu_i)}
 \geq \frac{1}{r_i^2\delta_i}
 =\frac{1}{\Delta_i}
 \geq \frac{1}{\rho}>1,
\]
where we used $\mu_{m_\nu}\leq\theta$, $\delta_i=\theta-\mu_i$,
and $\Delta_i\leq\rho$. Thus Proposition~\ref{prop:finite}
applies to $F_\nu$ with $s_0=1/\rho$.
Multiplying \eqref{eq:finite} by $t_{n,\nu}$ and setting
$a_\nu=t_{n,\nu}d(F_\nu)$ gives
\[
 K^{-1}a_\nu H_i\leq h_\nu\leq K a_\nu H_i.
\]
The normalized trace $c_i$ in \eqref{eq:trace-scalar} preserves
inequalities and satisfies $c_i(H_i)=1$, since $\int_X\omega=1$.
Applying $c_i$ to these bounds therefore gives
\[
 K^{-1}a_\nu\leq c_i(h_\nu)\leq K a_\nu.
\]
Combining the two estimates yields
\[
 K^{-2}c_i(h_\nu)H_i\leq h_\nu\leq K^2c_i(h_\nu)H_i.
\]
Since $h_\nu\to f^*G_n$ uniformly, \eqref{eq:trace-scalar} gives
$c_i(h_\nu)\to c_i(f^*G_n)$. Passing to the limit proves
\eqref{eq:terminal-bound} with $C=K^2$. Taking $n=i$ and
$f=\Id_{E_i}$ gives \eqref{eq:terminal-metric-comparison}.
\end{proof}

\subsection{A fixed-source approximation criterion}

\begin{prop}\label{prop:fixed-source}
Suppose that, along a cofinal sequence of target indices, there
are positive constants $m_n,M_n$ such that
\[
 m_nH_n\leq G_n\leq M_nH_n,\qquad
 \chi_n=\frac{M_n}{m_n},\qquad
 \chi_n r_n\delta_n\longrightarrow0.
\]
Then for every fixed $k$ and bounded holomorphic endomorphism $T$ of
$\cE$, there are holomorphic maps $f_{k,n}:E_k\to E_n$ with
\begin{align}
 \|I_nf_{k,n}-Q_nTI_k\|_{L^2,\HS}
 &\leq C_{k,\tau}\|T\|_{L^\infty,\op}
          \sqrt{\chi_n r_n\delta_n},\label{eq:correction}\\
 \|I_nf_{k,n}-TI_k\|_{L^2,\HS}
 &\longrightarrow0.\label{eq:fixed-source-approximation}
\end{align}
All norms here use $G_k$ on the fixed source and $H$ on the target.
\end{prop}
\begin{proof}
Put $u_{k,n}=I_n^*TI_k$ and $b_{k,n}=(\Id-Q_n)TI_k$.
Then $I_nu_{k,n}=Q_nTI_k$. In the orthogonal block decomposition
of the Chern connection,
\[
 \bar\partial u_{k,n}=-\eta_n b_{k,n},\qquad
 \|\eta_n\|_{L^2,\HS}^2=2\pi r_n\delta_n.
\]
Since $\|b_{k,n}(z)\|_{\op}\leq |T(z)|_{\op}\leq \|T\|_{L^\infty,\op}$ for any $z\in X_{\tau}$,
\begin{equation}\label{eq:forcing}
 \|\bar\partial u_{k,n}\|_{L^2(G_k^*\otimes G_n)}
 \leq\sqrt{2\pi r_n\delta_n}\,\|T\|_{L^\infty,\op}.
\end{equation}

In the finite-stage metrics $H_k,H_n$, the Hom bundle has central
curvature of positive slope $\mu_n-\mu_k$.
On the flat torus the Bochner--Kodaira identity gives a lower
spectral bound $c_\tau(\mu_n-\mu_k)$ for the Dolbeault Laplacian
on $(0,1)$-forms; see \cite[Sections~3.2 and~3.5]{Kobayashi}.
The nonzero spectrum of $\bar{\partial}\bar{\partial}^*$ agrees with that of
$\bar\partial^*\bar\partial$ on sections. Write $\|\cdot\|_H$ for the $L^2$ norm induced by
$H_k^*\otimes H_n$, and let $f_H$ be the orthogonal projection
of $v$ onto $H^0(\Hom(E_k,E_n))=\ker\bar\partial$.
Since $v-f_H$ is orthogonal to this kernel and
$\bar\partial(v-f_H)=\bar\partial v$, the preceding spectral
bound gives
\[
 c_\tau(\mu_n-\mu_k)\,\|v-f_H\|_H^2
 \leq \|\bar\partial v\|_H^2.
\]
For fixed $k$, we have
$\mu_n-\mu_k\geq(\theta-\mu_k)/2>0$ for all sufficiently large $n$.
Taking square roots and using the minimizing property of $f_H$, we obtain
\[
 \inf_{f\in H^0(\Hom(E_k,E_n))}\|v-f\|_H
 =\|v-f_H\|_H
 \leq C_{k,\tau}\|\bar\partial v\|_H,
 \qquad
 C_{k,\tau}=\sqrt{\frac{2}{c_\tau(\theta-\mu_k)}}.
\]
On the fixed source, $G_k$ and $H_k$ are uniformly equivalent.
Replacing $H_k^*\otimes H_n$ by $G_k^*\otimes G_n$ in both
$L^2$ norms gives the same estimate with constant
$C'_{k,\tau}\sqrt{\chi_n}$, where $C'_{k,\tau}$ is independent of $n$:
Take $v=u_{k,n}$ and let $f_{k,n}$ be its
$L^2(H_k^*\otimes H_n)$-orthogonal projection onto
$H^0(X,\Hom(E_k,E_n))$. Since $I_nu_{k,n}=Q_nTI_k$ and
$I_n:(E_n,G_n)\to(\cE,H)$ is an isometry, we have
\[
 \|I_nf_{k,n}-Q_nTI_k\|_{L^2,\HS}
 =\|f_{k,n}-u_{k,n}\|_{L^2(G_k^*\otimes G_n)}.
\]
The preceding estimate for this projection, together with
\eqref{eq:forcing}, gives \eqref{eq:correction}. 
Finally, $Q_n\to\Id$ strongly in every fiber and
$|b_{k,n}|_{\HS}^2\leq r_k\|T\|_{L^\infty,\op}^2$.
Dominated convergence on this fixed finite-rank source gives
$\|b_{k,n}\|_{L^2,\HS}\to0$, proving
\eqref{eq:fixed-source-approximation}.
\end{proof}

\subsection{Irreducibility on elliptic curves}

\begin{proof}[Proof of Theorem~\ref{thm:main}, case~\ref{item:elliptic}]
By Proposition~\ref{prop:elliptic-parallel}, every holomorphic
endomorphism is parallel. Choose a cofinal subsequence with
$\Delta_i\leq\rho<1$, and use its stages as sources and targets.
On this subsequence $r_i\delta_i\leq\rho/r_i\to0$. By \eqref{eq:terminal-metric-comparison}, we may take
$m_i=C^{-1}c_i(G_i)$ and $M_i=Cc_i(G_i)$ in
Proposition~\ref{prop:fixed-source}. Then $\chi_i=M_i/m_i=C^2$
along the chosen subsequence, so $\chi_i r_i\delta_i\to0$
and the proposition applies.

Let $P$ be a nonzero parallel orthogonal projection. Density and
compatibility give $PI_i\ne0$ for all sufficiently large
$i$. Fix such an $i$ and approximate $PI_i$ by $I_nf_{i,n}$
as in Proposition~\ref{prop:fixed-source}.
Write $A_n=I_n\circ f_{i,n}$ and $B=P\circ I_i$, both viewed as
maps from $E_i$ to $\cE$. By \eqref{eq:fixed-source-approximation},
$A_n\to B$ in $L^2$ for the Hilbert--Schmidt norm induced by $G_i$
on $E_i$ and $H$ on $\cE$. Take adjoints with respect to these
metrics. For $u,v$ in the same fiber of $E_i$, we have
\[
 (f_{i,n}^*G_n)(u,v)
 =H(A_nu,A_nv)
 =G_i(A_n^*A_nu,v).
\]
Thus $A_n^*A_n$ represents $f_{i,n}^*G_n$ with respect to $G_i$,
and similarly $B^*B$ represents $K_i=(P\circ I_i)^*H$.

To prove that $f_{i,n}^*G_n$ converges to $K_i=(P\circ I_i)^*H$
in $L^1$, write
\[
 A_n^*A_n-B^*B=A_n^*(A_n-B)+(A_n-B)^*B.
\]
The trace norm of each product is bounded by the product of the
Hilbert--Schmidt norms of its factors. Integrating and applying
Cauchy--Schwarz gives
\[
 \|A_n^*A_n-B^*B\|_{L^1,\mathrm{op}}
 \leq \bigl(\|A_n\|_{L^2,\HS}+\|B\|_{L^2,\HS}\bigr)
       \|A_n-B\|_{L^2,\HS}.
\]
Since $A_n\to B$ in $L^2$, the first factor is bounded and the
second tends to zero. Hence $f_{i,n}^*G_n\to K_i$ in $L^1$.
Moreover, $c_i(f_{i,n}^*G_n)\to c_i(K_i)>0$.
Passing to the limit in \eqref{eq:terminal-bound} yields
\[
 C^{-1}c_i(K_i)H_i\leq K_i\leq Cc_i(K_i)H_i.
\]
The inequalities first hold almost everywhere and then everywhere
by continuity. Set $S_i=I_i^*PI_i$, where the adjoint is taken with respect to
$G_i$ and $H$. Since $P$ is an orthogonal projection, we have
\[
 G_i(S_i u,u)=H(PI_i u,I_i u)=H(PI_i u,PI_i u)=K_i(u,u).
\]
Thus, for every nonzero fiber vector $u$, the Rayleigh quotient of
$S_i$ with respect to $G_i$ is $K_i(u,u)/G_i(u,u)$. Combining
the bounds for $K_i$ with \eqref{eq:terminal-metric-comparison}
gives
\[
 C^{-2}\frac{c_i(K_i)}{c_i(G_i)}
 \leq \frac{G_i(S_i u,u)}{G_i(u,u)}
 \leq C^2\frac{c_i(K_i)}{c_i(G_i)}.
\]
The ratio of the upper and lower bounds is $C^4$, so the condition
number of $S_i$ is at most $C^4$ on every fiber.
Corollary~\ref{cor:bounded-compressions} gives $P=\Id$.
Lemma~\ref{lem:parallel-simplicity} proves simplicity and
irreducibility.
\end{proof}

\section{The estimate in arbitrary positive genus}\label{sec:general}
In this section, we prove Theorem~\ref{thm:exact} and
case~\ref{item:general} of Theorem~\ref{thm:main}.
Only the assumption \eqref{eq:terminal-data} is used.
The arithmetic weights are those in \eqref{eq:arithmetic-weight};
in particular, $\mathcal R_r(\theta)\geq2(r-1)$.

\subsection{Projection gaps and spectral cuts}

Fix a fundamental polygon for $X$ and a triangulation of $X$.
Choose a spanning tree in the $1$-skeleton of the triangulation and
use a vertex of the tree as the common basepoint. Let
$\mathcal S_{\mathrm{side}}$ be the family of based loops representing
the side-pairing generators. For each edge outside the tree, choose an
orientation and form a based loop by following the tree to the initial
vertex, traversing the edge, and returning to the basepoint along the
tree. Denote the family of these non-tree edge loops by
$\mathcal S_{\mathrm{edge}}$.

Let $\mathcal S$ be a finite family of based loops containing both
$\mathcal S_{\mathrm{side}}$ and $\mathcal S_{\mathrm{edge}}$. For each
loop in $\mathcal S$ other than the chosen side-pairing loops, fix a
word in the side-pairing generators and their inverses representing
its based homotopy class.

\begin{figure}[htbp]
  \centering
  \resizebox{0.70\linewidth}{!}{

\begin{tikzpicture}[
  scale=3.65,
  mesh/.style={gray!42,line width=.28pt},
  tree/.style={black!80,line width=1.05pt},
  sideloop/.style={blue!72!black,line width=1.05pt},
  edgeloop/.style={orange,line width=.95pt,densely dashed},
  midarrow/.style={postaction={decorate},
    decoration={markings,mark=at position .50 with {\arrow{stealth}}}}
]

% Regular hyperbolic octagon of interior angle pi/4 in the unit disk.
% r: Euclidean vertex radius; c and s: center distance and radius
% of each Euclidean circle supporting a hyperbolic side.
\pgfmathsetmacro{\rvert}{sqrt((cot(22.5)^2-1)/(cot(22.5)^2+1))}
\pgfmathsetmacro{\cside}{(1+\rvert^2)/(2*\rvert*cos(22.5))}
\pgfmathsetmacro{\rside}{sqrt(\cside^2-1)}
\pgfmathsetmacro{\rhalf}{\cside-\rside}
\coordinate (O) at (0,0);

\foreach \i in {0,...,7}{
  \pgfmathsetmacro{\vang}{45*\i-22.5}
  \pgfmathsetmacro{\sang}{45*\i}
  \pgfmathsetmacro{\lang}{\sang+195}
  \pgfmathsetmacro{\rang}{\sang+165}
  \coordinate (V\i) at (\vang:\rvert);
  \coordinate (P\i) at (\vang:.34);
  \coordinate (C\i) at (\sang:\cside);
  \coordinate (L\i) at ($(C\i)+(\lang:\rside)$);
  \coordinate (R\i) at ($(C\i)+(\rang:\rside)$);
  \coordinate (M\i) at (\sang:\rhalf);
}

\draw[gray!55,densely dotted] (O) circle[radius=1];

% Triangulation, shown before the side identifications.
\foreach \i in {0,...,7}{
  \pgfmathtruncatemacro{\j}{mod(\i+1,8)}
  \draw[mesh] (O)--(P\i)--(V\i)
    (P\i)--(P\j) (P\i)--(L\i) (P\i)--(R\i)--(P\j);
}
\foreach \i/\lab in {
  0/a_1,1/b_1,2/{a_1^{-1}},3/{b_1^{-1}},
  4/a_2,5/b_2,6/{a_2^{-1}},7/{b_2^{-1}}}{
  \pgfmathsetmacro{\sang}{45*\i}
  \pgfmathsetmacro{\begang}{\sang+225}
  \pgfmathsetmacro{\endang}{\sang+135}
  \draw[gray!65,midarrow] (V\i)
    arc[start angle=\begang,end angle=\endang,radius=\rside];
  \node[font=\small] at (\sang:.85) {$\lab$};
}

% Full spanning tree of the quotient triangulation.
\foreach \i in {0,2,3,4,5,6,7}{
  \draw[tree] (O)--(P\i);
}
\draw[tree] (V0)--(P0) (V1)--(P1);
\foreach \i in {0,1,4,5}{
  \draw[tree] (L\i)--(P\i)--(R\i);
}

% Each blue loop leaves O via one side midpoint and returns from
% the identified midpoint of the paired side.
\foreach \i/\j in {0/2,1/3,4/6,5/7}{
  \draw[sideloop,midarrow] (O)--(M\i);
  \draw[sideloop,midarrow] (M\j)--(O);
  \fill[blue!72!black] (M\i) circle[radius=.012];
  \fill[blue!72!black] (M\j) circle[radius=.012];
}

% Orange loop: O -> P0 -> V0 ~ V1 -> P1 -> O.
% The last segment is the non-tree edge e.
% The other segments are drawn slightly off the tree for legibility.
\draw[edgeloop,midarrow] (O) to[bend right=12] (P0);
\draw[edgeloop,midarrow] (P0) to[bend right=12] (V0);
\draw[edgeloop,midarrow] (V1) to[bend right=12] (P1);
\draw[edgeloop,midarrow] (P1)--(O)
  node[pos=.56,above left=2pt,font=\small,text=orange] {$e$};

\foreach \i in {0,...,7}{
  \foreach \vtx in {P,L,R,V}{
    \fill (\vtx\i) circle[radius=.011];
  }
  \pgfmathsetmacro{\vang}{45*\i-22.5}
  \node[font=\scriptsize,fill=white,inner sep=1pt]
    at (\vang:.93) {$q$};
}
\fill (O) circle[radius=.011];
\node[font=\scriptsize,below left=1pt,fill=white,inner sep=1pt]
  at (O) {$x_0$};
\end{tikzpicture} }
  \caption{A genus-two fundamental octagon with the spanning tree (black),
side-pairing loops (blue), and a non-tree edge loop $e$ (dashed orange).}
  \label{fig:fundamental-octagon-loops}
\end{figure}
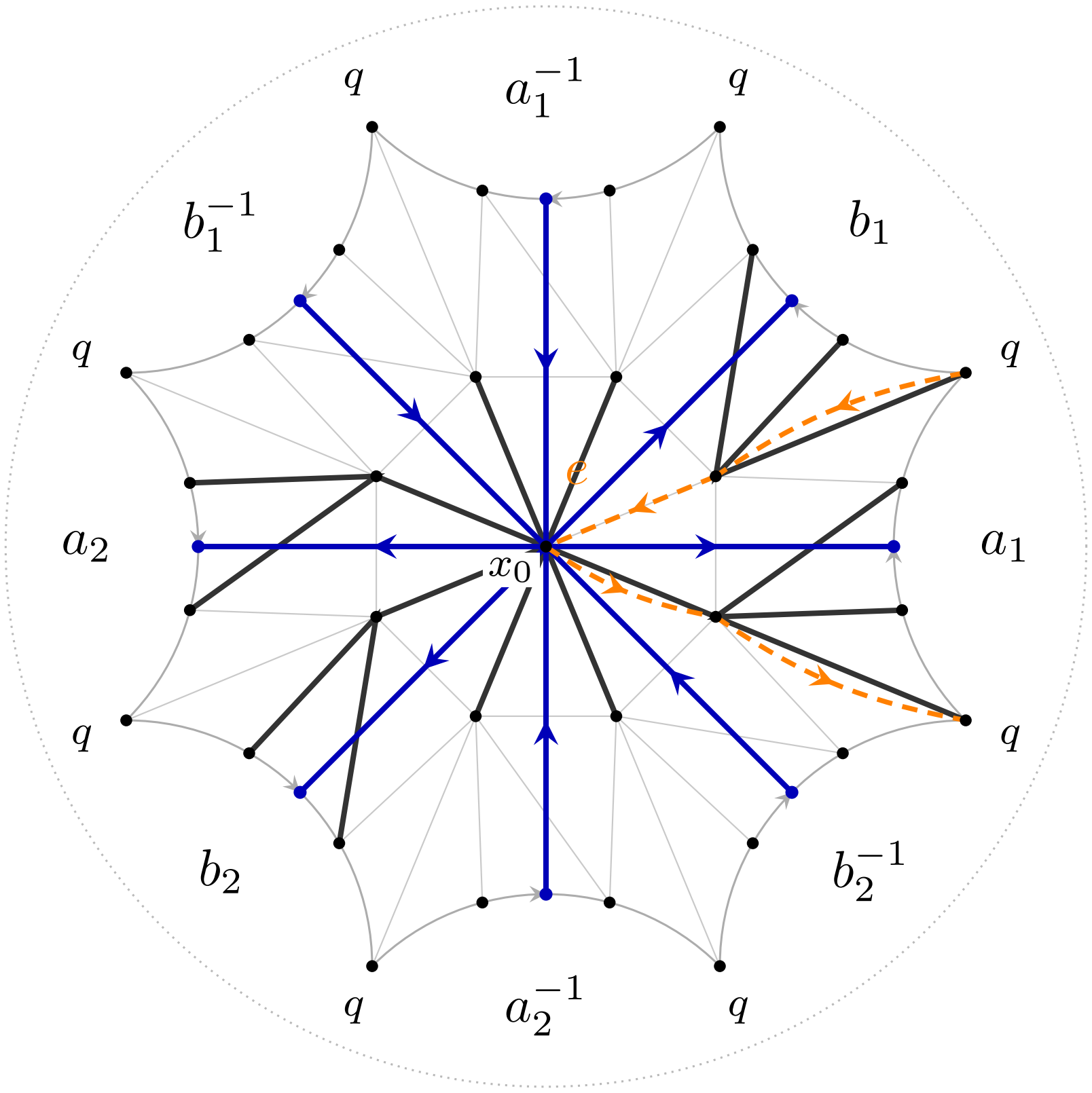

For each $\gamma\in\mathcal S$, let $U_\gamma$ be a unitary
representative of the projective holonomy on $\cH=\cE_{x_0}$.
For a Hilbert--Schmidt operator $B$ on $\cH$, define 
\begin{equation}\label{eq:holonomy-energy}
 \mathcal D(B)=\sum_{\gamma\in\mathcal S}
   \|U_\gamma BU_\gamma^{-1}-B\|_{\HS}^2.
\end{equation}
The scalar ambiguity in $U_\gamma$ has no effect on $\mathcal{D}(B)$.

\begin{lem}\label{lem:gap}
There is $c_X>0$ such that every rank-$k$ orthogonal projection
$R$ in $\cH$ satisfies
\begin{equation}\label{eq:gap}
 \mathcal D(R)\geq c_X\dist(k\theta,\Z).
\end{equation}
\end{lem}
\begin{proof}
First let $\Pi$ be a smooth global rank-$k$ orthogonal projection,
and give $F=\ran\Pi$ its projected connection. Its curvature is
\[
 F_F=\Pi F_D\Pi+\Pi(D\Pi\wedge D\Pi)\Pi.
\]
Chern--Weil theory and integrality of $\deg F$ give
\begin{equation}\label{eq:global-gap}
 \dist(k\theta,\Z)
 \leq|\deg F-k\theta|
 \leq C_X\|D\Pi\|_{L^2,\HS}^2.
\end{equation}
The bundle $F$ need not be holomorphic.

To apply these inequalities to $R$, we need to construct a global projection from $R$. We first construct a
continuous self-adjoint section $B$. For each vertex $v$, let $P_v$
be the parallel transport along the unique path in the spanning tree
from $x_0$ to $v$, and set $R_v=P_vRP_v^{-1}$.

The induced connection on the endomorphism bundle is flat, since
$F_D$ is scalar. For $x$ in a simplex $\sigma=[v_0,v_1,v_2]$, let
$\mathsf P^\sigma_{v_i\to x}$ be parallel transport on endomorphisms
along any path in $\sigma$ from $v_i$ to $x$. Define
\[
 B(x)=\sum_{i=0}^2\lambda_i(x)\,
       \mathsf P^\sigma_{v_i\to x}(R_{v_i}),
\]
where $\lambda_i$ are the barycentric coordinates of $x$. Thus
the three summands are endomorphisms of the same fiber $\cE_x$.
On a common edge, only the two endpoint terms remain, and their
transports can both be taken along the edge. Hence the definitions
agree there. This gives a continuous, piecewise smooth self-adjoint
section $B$.

In a parallel trivialization over $\sigma$, write $A_i$ for the
constant representative of $R_{v_i}$. Since $\sum_i d\lambda_i=0$,
\[
 DB=\sum_{i=1}^2 d\lambda_i\otimes(A_i-A_0).
\]
For an oriented edge $e:u\to v$, let $\gamma_e$ follow the tree
from $x_0$ to $u$, traverse $e$, and return to $x_0$ along the tree
from $v$. Transporting the difference of the endpoint projections
back to $x_0$ identifies its Hilbert--Schmidt norm with
$\|U_{\gamma_e}RU_{\gamma_e}^{-1}-R\|_{\HS}$. This difference
vanishes for tree edges, and the other edge loops belong to
$\mathcal S$. Squaring the formula for $DB$, integrating on each
simplex, and summing therefore gives
\[
 \|DB\|_{L^2,\HS}^2\le C_X\mathcal D(R).
\]

Set $\varepsilon=1/64$. If $\mathcal D(R)\geq\varepsilon$, then
\[
 \mathcal D(R)\geq 2\varepsilon\,\dist(k\theta,\mathbb Z),
\]
since the distance to $\mathbb Z$ is at most $1/2$. We may therefore
assume $\mathcal D(R)<\varepsilon$. In a flat endomorphism
trivialization over a simplex, let $A_0$ be one of its vertex
projections. The edge estimates and the convexity of the interpolant
give
\[
 \|B(x)-A_0\|_{\mathrm{op}}\leq \mathcal D(R)^{1/2}<1/8.
\]

To apply \eqref{eq:global-gap} to a smooth projection, first approximate
$B$ by smooth self-adjoint Hilbert--Schmidt sections $B_\delta$, using
local convolution and a partition of unity. We take the approximation
uniformly in Hilbert--Schmidt norm and in $H^1$. For sufficiently small
$\delta$, we have $\|B_\delta(x)-A_0\|_{\mathrm{op}}<1/4$ on each simplex.
Consequently, $\operatorname{Spec} B_\delta(x)$ lies in
$(-1/4,1/4)\cup(3/4,5/4)$. Let $\Gamma$ be the positively oriented circle
$|z-1|=1/2$. The orthogonal projection onto the spectral subspace
corresponding to the cluster near $1$ is given by the Riesz integral
\cite[Ch.~VIII, \S\,7]{Yosida1980}:
\[
 \Pi_\delta(x)
 =\mathbf 1_{(1/2,\infty)}(B_\delta(x))
 =\frac{1}{2\pi i}\int_\Gamma (zI-B_\delta(x))^{-1}\,dz.
\]
Indeed, the scalar contour integral of $(z-\lambda)^{-1}$ is $1$ on
the enclosed part of the spectrum and $0$ on the other part, after
division by $2\pi i$. The contour stays in the resolvent set along
$(1-t)A_0+tB_\delta(x)$ for $0\leq t\leq 1$. The corresponding
projections vary continuously in operator norm, so their rank is
constant and equals $\operatorname{rank}A_0=k$.

Writing $G_\delta(z)=(zI-B_\delta)^{-1}$, differentiation gives
\[
 D\Pi_\delta
 =\frac{1}{2\pi i}\int_\Gamma G_\delta(z)(DB_\delta)G_\delta(z)\,dz.
\]
On $\Gamma$ the resolvent has operator norm at most $4$, since the
distance to the spectrum is at least $1/4$. Using
$\|ATC\|_{\HS}\leq\|A\|_{\mathrm{op}}\|T\|_{\HS}\|C\|_{\mathrm{op}}$
and the fact that $\Gamma$ has length $\pi$, we obtain
$\|D\Pi_\delta\|_{\HS}\leq 8\|DB_\delta\|_{\HS}$ pointwise.
Applying \eqref{eq:global-gap} to $\Pi_\delta$ and letting
$\delta\to0$ therefore gives
\[
 \dist(k\theta,\mathbb Z)
 \leq C_X\|DB\|_{L^2,\HS}^2
 \leq C_X'\mathcal D(R).
\]
Together with the large-energy case, this proves \eqref{eq:gap}.
All constants are independent of $k$ and of the dimension of the fiber.
\end{proof}

\begin{lem}\label{lem:cuts}
Let $R$ be a rank-$r$ orthogonal projection, $r\geq2$, and let
$B=RBR=B^*$ with $\|B\|_{\op}\leq M$.
There is a real number $a\in[-M,M]$ such that
\begin{equation}\label{eq:cuts}
 \|B-aR\|_{\op}^2\leq
 C_X\mathcal R_r(\theta)
 \bigl(\mathcal D(B)+M^2\mathcal D(R)\bigr).
\end{equation}
\end{lem}
\begin{proof}
Write the eigenvalues of $B$ on $R\cH$ as
$\lambda_1\leq\cdots\leq\lambda_r$ and set
$a=(\lambda_1+\lambda_r)/2$.
If all eigenvalues coincide, the assertion is immediate.
Otherwise set $C=B-aR$. List its negative eigenvalues, with
multiplicity, as $\nu_1\leq\cdots\leq\nu_l<0$, and put
$\nu_{l+1}=0$. Here $l<r$.
Let \(e_1,\ldots,e_l\) be orthonormal eigenvectors of \(C\) with \(Ce_j=\nu_j e_j\). For \(1\le k\le l\), let \(R_k\) be the orthogonal projection of \(\mathcal H\) onto \(\operatorname{span}\{e_1,\ldots,e_k\}\). 
Extend the chosen negative eigenvectors to an orthonormal eigenbasis
$(e_u)_u$ of $C$ in $\mathcal H$, and write $Ce_u=\mu_u e_u$.
Thus $(\mu_u)_u$ records the actual eigenvalues on the full basis,
including positive and zero eigenvalues. The convention
$\nu_{l+1}=0$ is used only to define the last negative spectral jump.
For a unitary $U$, let $U_{uv}$ denote its matrix entries in this basis.
Then
\[
 \|UCU^{-1}-C\|_{\mathrm{HS}}^2
 =\|UC-CU\|_{\mathrm{HS}}^2
 =\sum_{u,v}(\mu_u-\mu_v)^2|U_{uv}|^2.
\]  For each pair $(u,v)$, the squared difference $(\mu_u-\mu_v)^2$ dominates the
sum of the squared successive negative spectral jumps separating
that pair. Consequently Lemma~\ref{lem:gap} gives
\[
 \mathcal D(C)\geq
 \sum_{k=1}^l(\nu_{k+1}-\nu_k)^2\mathcal D(R_k)
 \geq c_X\sum_{k=1}^l
 \dist(k\theta,\Z)(\nu_{k+1}-\nu_k)^2.
\]
Weighted Cauchy--Schwarz now yields
\[
 \|C\|_{\op}^2
 =\nu_1^2
 \leq\mathcal R_r(\theta)
   \sum_{k=1}^l\dist(k\theta,\Z)(\nu_{k+1}-\nu_k)^2
 \leq c_X^{-1}\mathcal R_r(\theta)\mathcal D(C).
\]
Finally,
$\mathcal D(C)\leq2\mathcal D(B)+2M^2\mathcal D(R)$.
\end{proof}

\subsection{Averaging and scalar approximation}

\begin{prop}\label{prop:scalar}
There is $K_X>0$ such that for every parallel self-adjoint
endomorphism $T\in \End_b(\cE)$ with $\|T\|_{L^\infty,\op}\leq M$ and every
$i$ with $r_i\geq2$, there is some constant $a_i\in[-M,M]$ satisfying
\begin{equation}\label{eq:scalar}
 \|I_i^*TI_i-a_i\Id_{E_i}\|_{L^2,\op;G_i}^2
 \leq K_XM^2r_i\delta_i\mathcal R_{r_i}(\theta).
\end{equation}
The constant $K_X$ is independent of $T$, $i$, and $\theta$.
\end{prop}
\begin{proof}

We prove the estimate for an arbitrary smooth orthogonal projection \(Q\) of finite rank \(r\ge2\). Since \(Q\) is smooth in the operator norm, \(DQ\) is bounded. Differentiating \(Q^2=Q\) gives \(DQ=(DQ)Q+Q(DQ)\), so \(DQ\) has rank at most \(2r\) and is therefore Hilbert–Schmidt. We put
$e=\|DQ\|_{L^2,\HS}$. Trivialize the flat endomorphism bundle on
the fixed polygon $\Omega$. The parallel endomorphism $T$ becomes
a constant operator $T_0$ commuting with all holonomy operators.
Since $\int_\Omega\omega=1$, set $\bar Q=\int_\Omega Q\,\omega$.

Put $F=Q-\bar Q$. Since $\int_\Omega F\,\omega=0$ and $dF=DQ$ in the
flat trivialization, the Poincar\'e inequality gives
$\|F\|_{L^2(\Omega),\HS}\leq C_X e$, and hence
$\|F\|_{H^1(\Omega),\HS}\leq C_X e$. The Sobolev trace inequality then gives \(\|F|_{\partial\Omega}\|_{L^2(\partial\Omega),\mathrm{HS}}\le C_Xe\), where \(F|_{\partial\Omega}\) denotes the boundary restriction of \(F\) on the cut polygon.
For the scalar inequalities on Lipschitz domains, see
\cite[Lemma~3.30 and Theorem~3.10]{ErnGuermond2021}, with the mean
functional $f\mapsto\int_\Omega f\,\omega$ in Lemma~3.30.
On the fixed polygon, the area and boundary measures and the Sobolev
norms are comparable to those in planar coordinates.
To obtain the Hilbert-Schmidt operator-valued estimates, expand $F$ in an orthonormal
basis of the Hilbert--Schmidt space. Each scalar coefficient has
zero mean, and its trace is the corresponding coefficient of \(F|_{\partial\Omega}\). Apply the scalar bounds to the coefficients,
square, and sum by Parseval's identity. The resulting constants do
not depend on the rank.

Let \(\gamma\) be the based loop associated with the side pairing \(s\to s'\): travel from \(x_0\) to \(x\in s\) inside the cut polygon, pass to the corresponding point \(x'\in s'\) under the identification, and return to \(x_0\) inside the polygon. With this orientation, the boundary values in the flat trivialization satisfy \(Q(x')=U_\gamma Q(x)U_\gamma^{-1}\). Subtracting the constant $\bar Q$ gives
\[
 U_\gamma\bar Q U_\gamma^{-1}-\bar Q
 = F(x')-U_\gamma F(x)U_\gamma^{-1}.
\]
Here \(F(x)\) and \(F(x')\) denote the boundary values of \(F\) on \(s\) and \(s'\), respectively, and the left-hand side is independent of $x$. Integrating over $s$,
using the equality of the paired arclength measures and the
unitary invariance of the Hilbert--Schmidt norm, gives

\[
\begin{aligned}
 |s|\,\|U_\gamma\bar Q U_\gamma^{-1}-\bar Q\|_{\HS}^2
 &\leq 2\bigl(\|F\|_{L^2(s'),\HS}^2+\|F\|_{L^2(s),\HS}^2\bigr)\\
 &\leq 2\|F|_{\partial\Omega}\|_{L^2(\partial\Omega),\HS}^2\\
 &\leq C_X e^2 .
\end{aligned}
\]
Since the side lengths are fixed and positive, each side-pairing
generator has conjugation defect bounded by $C_X e$. For a fixed word
in the side-pairing generators and their inverses, the defect is
bounded by the sum of the defects of its letters, by telescoping
and unitary invariance. The ambiguity by scalars in the unitary
lifts does not affect conjugation. Summing the squared defects over
the fixed family $\mathcal S$, we obtain
\begin{equation}\label{eq:average}
 \|Q-\bar Q\|_{L^2,\HS}\leq C_X e,\qquad
 \mathcal D(\bar Q)\leq C_X e^2.
\end{equation}

Let $A_X>0$ be a Poincar\'e constant for the fixed polygon $\Omega$,
with respect to the area form $\omega$: for every scalar
$f\in H^1(\Omega)$ with $\int_\Omega f\,\omega=0$,
\[
 \|f\|_{L^2(\Omega)}\leq A_X\|df\|_{L^2(\Omega)}.
\]
Applying this inequality to the Hilbert--Schmidt coordinates of
$F=Q-\bar Q$ gives
\[
 \|F\|_{L^2(\Omega),\HS}\leq A_Xe,\qquad
 \|F\|_{H^1(\Omega),\HS}\leq \sqrt{1+A_X^2}\,e.
\]

Let $\varepsilon_X=(4A_X)^{-1}$. We first consider the case
$e<\varepsilon_X$. It is straightforward to check that the average $\bar Q$ is a positive trace-class
contraction with $\tr\bar Q=r$. Since $Q^2=Q$ and
$\int_\Omega\omega=1$, we have
\[
 \tr(\bar Q-\bar Q^2)=r-\|\bar{Q}\|^2_{\HS}
 =\int_\Omega\|Q-\bar Q\|_{\HS}^2\,\omega
 \leq A_X^2e^2<\frac1{16}.
\]
A spectral value $t\in[1/4,3/4]$ would be an eigenvalue of the
compact operator $\bar Q$ and would contribute
$t(1-t)\geq 3/16$ to the trace on the left. Since all contributions
are nonnegative, there is no such spectral value.

Set $R=\mathbf1_{(1/2,\infty)}(\bar Q)$. For $0\leq t\leq1$,
\[
 |\mathbf1_{(1/2,\infty)}(t)-t|\leq 2t(1-t),
 \qquad
 |\mathbf1_{(1/2,\infty)}(t)-t|^2\leq t(1-t).
\]
Applying these inequalities to the eigenvalues of $\bar Q$ gives
\[
 |\rank R-r|
 \leq 2\tr(\bar Q-\bar Q^2)<1,
 \qquad
 \|R-\bar Q\|_{\HS}^2
 \leq\tr(\bar Q-\bar Q^2)\leq A_X^2e^2.
\]
Thus $\rank R=r$ and $\|R-\bar Q\|_{\HS}\leq A_Xe$.

For each $\gamma\in\mathcal S$, unitary invariance and the triangle
inequality give
\[
 \|U_\gamma R U_\gamma^{-1}-R\|_{\HS}
 \leq \|U_\gamma\bar Q U_\gamma^{-1}-\bar Q\|_{\HS}
      +2A_Xe .
\]
Taking the $\ell^2$ norm over $\gamma\in\mathcal S$ and using
\eqref{eq:average}, we obtain $\mathcal D(R)\leq C_Xe^2$.
Also, since $\int_\Omega\omega=1$
\begin{equation}\label{eq:compare Q and R}
 \|Q-R\|_{L^2,\HS}
 \leq \|Q-\bar Q\|_{L^2,\HS}+\|\bar Q-R\|_{\HS}
 \leq 2A_Xe .
\end{equation}

Set $B=RT_0R$, where $T_0$ is the restriction of $T$ on the base point $x_0$. Since $T_0$ commutes with the holonomy operators
and $\|T_0\|_{\op}\leq M$, we have
$\mathcal D(B)\leq 4M^2\mathcal D(R)$.
Lemma~\ref{lem:cuts} supplies $a\in[-M,M]$ such that
\begin{equation}\label{eq:centralize B}
\|B-aR\|_{\mathrm{op}}^2
\le \frac{2}{c_X}\mathcal R_r(\theta)
 \bigl(\mathcal D(B)+M^2\mathcal D(R)\bigr)
\le \frac{10}{c_X}M^2\mathcal R_r(\theta)\mathcal D(R)
\le C_XM^2\mathcal R_r(\theta)e^2.
\end{equation}
To transfer the estimate back to $Q$, note that
\begin{equation}\label{eq:compare centralized Q and R}
 \|(QT_0Q-aQ)-(RT_0R-aR)\|_{L^2,\op}
 \leq (2M+|a|)\|Q-R\|_{L^2,\HS}
 \leq 6MA_Xe.
\end{equation}
Here, the first inequality comes from the equation \[
(QT_0Q-aQ)-(RT_0R-aR)
=(Q-R)T_0Q+RT_0(Q-R)-a(Q-R)
\] and the facts that $\|Q\|_{\op}\leq 1, \|R\|_{\op}\leq 1$ and the assumption $\|T_0\|_{\op}\leq M$, the second inequality follows by the fact $|a|\leq M$ and \eqref{eq:compare Q and R}. 

Since $\mathcal R_r(\theta)\geq2$, the error term $6MA_Xe$ can be absorbed into the
estimate for $B-aR$. In the flat trivialization, $T$ is represented
by $T_0$, so combing \eqref{eq:centralize B} and \eqref{eq:compare centralized Q and R}we obtain
\begin{equation}\label{eq:Q-scalar}
 \|QTQ-aQ\|_{L^2,\op}^2
 \leq C_XM^2\mathcal R_r(\theta)e^2.
\end{equation}

If $e\geq\varepsilon_X$, take $a=0$. Since $Q$ is an orthogonal
projection and $X$ has area one, $\|QTQ\|_{L^2,\op}^2\leq M^2$.
On the other hand,
$\mathcal R_r(\theta)e^2\geq 2\varepsilon_X^2=1/(8A_X^2)$.
Thus \eqref{eq:Q-scalar} also holds in this case after increasing
$C_X$ to at least $8A_X^2$.

Apply \eqref{eq:Q-scalar} to $Q_i=I_iI_i^*$ and use \eqref{eq:energy},
absorbing $4\pi$ into $K_X$.
\end{proof}

\begin{rem}[Scalar approximation in an arbitrary ambient bundle]
\label{rem:ambient-scalar}
The proof of Proposition~\ref{prop:scalar} also applies when
$J_i:E_i\to\mathcal F$ are holomorphic subbundle embeddings
into any smooth Hermitian holomorphic Hilbert bundle with
$F_{D_{\mathcal F}}=-2\pi\ii\,\theta\omega\Id_{\mathcal F}$.
For $g_i=J_i^*H_{\mathcal F}$ and any parallel self-adjoint
endomorphism $A$ of $\mathcal F$ with
$\|A\|_{L^\infty,\op}\leq M$, it gives
\[
 \|J_i^*AJ_i-a_i\Id_{E_i}\|_{L^2,\op;g_i}^2
 \leq K_XM^2r_i\delta_i\mathcal R_{r_i}(\theta)
\]
for some $a_i\in[-M,M]$, with the same geometric constant
$K_X$. Indeed, \eqref{eq:Q-scalar} is proved for any smooth
finite-rank orthogonal projection; for the projection onto
$J_i(E_i)$, the same Chern--Weil formula gives its energy
$4\pi r_i\delta_i$. Neither density of the union of these
subbundles nor \eqref{eq:terminal-convergence} is used.
\end{rem}

\subsection{Simplicity and the logarithmic criterion}

\begin{proof}[Proof of Theorem~\ref{thm:exact}]
Fix the constant $K_X$ in Proposition~\ref{prop:scalar} and set
\[
 \kappa_X=\frac{1}{4K_X}.
\]
Condition \eqref{eq:exact-condition} supplies a cofinal subsequence
on which $r_i\delta_i\mathcal R_{r_i}(\theta)$ is bounded.
Since $\mathcal R_{r_i}(\theta)\geq2(r_i-1)\to\infty$,
we have $r_i\delta_i\to0$ along this subsequence.
Proposition~\ref{prop:parallel} makes every holomorphic
endomorphism parallel.

If a nontrivial parallel orthogonal projection $P$ existed,
Proposition~\ref{prop:scalar}, with $M=1$, and
Lemma~\ref{lem:endpoints} would give
\[
 \frac14\leq
 \liminf_i\|I_i^*PI_i-a_i\Id\|_{L^2,\op;G_i}^2
 \leq K_X\liminf_i r_i\delta_i\mathcal R_{r_i}(\theta)
 <\frac14,
\]
a contradiction. In particular, the holonomy is irreducible.

Lemma~\ref{lem:parallel-simplicity} now proves the assertion.
\end{proof}

\begin{lem}\label{lem:rational}
Let $p,r$ be coprime, $r\geq2$, and
$0<\theta-p/r=\delta\leq1/(2r^2)$. Then
\begin{equation}\label{eq:rational-weight}
 \mathcal R_r(\theta)\leq4r\log(2r).
\end{equation}
\end{lem}
\begin{proof}
Put $w_k=\dist(kp/r,\Z)$ for $1\leq k<r$.
Since $w_k\geq1/r$ and $k\delta\leq1/(2r)$,
\[
 \dist(k\theta,\Z)\geq w_k-k\delta\geq w_k/2.
\]
Multiplication by $p$ permutes the nonzero residues modulo $r$,
so, with $H_m=\sum_{k=1}^m1/k$,
\[
 \sum_{k=1}^{r-1}w_k^{-1}
 \leq2rH_{\lfloor r/2\rfloor}\leq2r\log(2r).
\]
For the last bound use $H_m\leq1+\log m$ and $m\leq r/2$.
Doubling this estimate proves \eqref{eq:rational-weight}.
\end{proof}

\begin{proof}[Proof of Theorem~\ref{thm:main}, case~\ref{item:general}]
Set $\varepsilon_X=\kappa_X/4=1/(16K_X)$.
Choose a cofinal subsequence of coprime pairs along which
$r_i^2\log(2r_i)\delta_i$ converges to a number smaller than
$\varepsilon_X$. On this subsequence $r_i^2\delta_i\to0$,
so Lemma~\ref{lem:rational} eventually applies. It gives
\[
 \liminf_i r_i\delta_i\mathcal R_{r_i}(\theta)
 \leq4\liminf_i r_i^2\log(2r_i)\delta_i
 <4\varepsilon_X=\kappa_X.
\]
Theorem~\ref{thm:exact} proves the assertion.
\end{proof}

% Added section: uniqueness for a fixed embedded tower.
\section{Uniqueness of the Hermitian--Einstein completion}
\label{sec:uniqueness}

We compare two completions satisfying \eqref{eq:terminal-data} for
the same bundles and the same inclusion maps in \eqref{eq:tower}.
Write them as
\[
 (\cE^{(a)},H^{(a)},D^{(a)},I_i^{(a)}),\qquad a=1,2,
 \qquad G_i^{(a)}=(I_i^{(a)})^*H^{(a)}.
\]
No fixed-layer convergence as in \eqref{eq:terminal-convergence}
is assumed in this section, except when discussing subsequential
limits explicitly. In particular, the two completions need not
to be obtained from the same sequence of finite-rank metrics.

Put
\begin{equation}\label{eq:diagonal-setup}
 \begin{gathered}
 \mathcal F=\cE^{(1)}\oplus\cE^{(2)},\qquad
 H_{\mathcal F}=H^{(1)}\oplus H^{(2)},\qquad
 D_{\mathcal F}=D^{(1)}\oplus D^{(2)},\\
 J_i(v)=(I_i^{(1)}v,I_i^{(2)}v),\qquad
 V_i=J_i(E_i),\qquad
 g_i=J_i^*H_{\mathcal F}=G_i^{(1)}+G_i^{(2)}.
 \end{gathered}
\end{equation}
Each $V_i$ is a holomorphic subbundle of rank $r_i$ and degree
$d_i$, and the $V_i$ form an increasing sequence. Let $Q_i^\Delta$
be the $H_{\mathcal F}$-orthogonal projection onto $V_i$.
Since $F_{D_{\mathcal F}}=-2\pi\ii\,\theta\omega\Id_{\mathcal F}$,
the finite-rank Chern--Weil calculation in Lemma~\ref{lem:energy}
gives
\begin{equation}\label{eq:diagonal-energy}
 \|D_{\mathcal F}Q_i^\Delta\|_{L^2,\HS}^2
 =4\pi r_i\delta_i.
\end{equation}

\subsection{The parallel relation determined by the diagonal}

\begin{lem}
\label{lem:diagonal-parallel}
Suppose $\liminf_i r_i\delta_i=0$. There is a smooth parallel
orthogonal projection $P$ of $\mathcal F$ such that, for almost
every $x\in X$,
\begin{equation}\label{eq:diagonal-ae-closure}
 \ran P_x=\overline{\bigcup_i V_{i,x}}.
\end{equation}
Moreover, $V_i\subset\ran P$ at every point of $X$, for every $i$.
\end{lem}
\begin{proof}
The increasing projections $Q_i^\Delta(x)$ converge strongly
in each fiber to the orthogonal projection $Q_\infty(x)$ onto
$\overline{\bigcup_i V_{i,x}}$. Choose a cofinal subsequence
$i_\nu$ with $r_{i_\nu}\delta_{i_\nu}\to0$.

On a sufficiently small coordinate disk $D$, choose a
projectively flat unitary trivialization of $\mathcal F$.
Such a trivialization exists because the curvature is scalar;
the induced connection on its endomorphism bundle is the
ordinary differential. Fix vectors $u,v$ in the model Hilbert
space and set
\[
 f_\nu(x)=\langle Q_{i_\nu}^\Delta(x)u,v\rangle.
\]
These functions are uniformly bounded and converge pointwise
to $\langle Q_\infty(x)u,v\rangle$. On relatively compact disks
they therefore converge in $L^2(D)$, whereas
\[
 \|df_\nu\|_{L^2(D)}
 \leq \|u\|\,\|v\|\,
       \|D_{\mathcal F}Q_{i_\nu}^\Delta\|_{L^2(D),\HS}
 \longrightarrow0
\]
by \eqref{eq:diagonal-energy}. The limiting matrix coefficient has
zero distributional differential and hence is constant almost
everywhere. Applying this to all pairs in a countable dense
set of vectors gives, on one common set of full measure, a
single constant operator representing $Q_\infty$. It is an
orthogonal projection because $Q_\infty(x)$ is one. These local
representatives agree on overlaps: they agree almost everywhere
there and are smooth. They consequently define a smooth
parallel orthogonal projection $P$ with
\eqref{eq:diagonal-ae-closure}.

For a smooth local section $s$ of any fixed $V_i$, one has
$Q_j^\Delta s=s$ for all $j\geq i$. Thus $Ps=s$ almost
everywhere. Both sides are smooth, so this equality holds
everywhere. This proves the last assertion.
\end{proof}

The lemma asserts an almost-everywhere description of the
closed diagonal relation. It does not yet assert that this
relation is the graph of an operator. In particular, closability
has not been assumed.

\subsection{Exclusion of a dense diagonal graph}

\begin{prop}\label{prop:diagonal-proper}
Under \eqref{eq:exact-condition}, the projection $P$ in
Lemma~\ref{lem:diagonal-parallel} is not the identity. In fact,
$\bigcup_i V_{i,x}$ is not dense in $\mathcal F_x$ at any
$x\in X$.
\end{prop}
\begin{proof}
Use the constant $K_X$ of Proposition~\ref{prop:scalar}, so that
$\kappa_X=1/(4K_X)$. Choose a cofinal subsequence $i_\nu$
such that
\begin{equation}\label{eq:uniqueness-arithmetic-subsequence}
 r_{i_\nu}\delta_{i_\nu}
       \mathcal R_{r_{i_\nu}}(\theta)\longrightarrow L
       <\frac1{4K_X}.
\end{equation}
Since $\mathcal R_r(\theta)\geq2(r-1)$ and $r_i\to\infty$,
this subsequence also has $r_{i_\nu}\delta_{i_\nu}\to0$.
Lemma~\ref{lem:diagonal-parallel} therefore applies.

Consider the parallel coordinate projection and its compressions
\[
 R=\begin{pmatrix}\Id_{\cE^{(1)}}&0\\0&0\end{pmatrix},
 \qquad C_i=J_i^*RJ_i\in\End(E_i),
\]
where the adjoint of $J_i$ uses $g_i$ and $H_{\mathcal F}$.
Thus $J_i$ is an isometry and for every \(x\in X\) and \(u,v\in E_{i,x}\)
\begin{equation}\label{eq:diagonal-compression}
 g_i(C_i u,v)=G_i^{(1)}(u,v),\qquad 0<C_i<\Id_{E_i}.
\end{equation}
The ambient form of scalar approximation in
Remark~\ref{rem:ambient-scalar}, applied to $R$ and $J_i$,
gives constants $a_i\in[-1,1]$ satisfying
\begin{equation}\label{eq:diagonal-scalar-bound}
 \|C_i-a_i\Id\|_{L^2,\op;g_i}^2
 \leq K_Xr_i\delta_i\mathcal R_{r_i}(\theta).
\end{equation}
This application does not require the diagonal union to be dense.

Suppose $P=\Id_{\mathcal F}$. Then
\eqref{eq:diagonal-ae-closure} says that the diagonal union is
dense in $\mathcal F_x$ for almost every $x$. At each such
point, its vectors approximate unit vectors in both $\ran R_x$
and $\ker R_x$. The Rayleigh-quotient argument of
Lemma~\ref{lem:endpoints} consequently gives
\[
 \lambda_{\min}(C_i(x))\downarrow0,\qquad
 \lambda_{\max}(C_i(x))\uparrow1.
\]
For every real $a_i$,
\[
 \|C_i(x)-a_i\Id\|_{\op;g_i}
 \geq\frac{\lambda_{\max}(C_i(x))
                   -\lambda_{\min}(C_i(x))}{2}.
\]
Fatou's lemma and $\int_X\omega=1$ imply
\[
 \frac14
 \leq\liminf_{\nu\to\infty}
       \|C_{i_\nu}-a_{i_\nu}\Id\|_{L^2,\op;g_{i_\nu}}^2
 \leq\limsup_{\nu\to\infty}
       \|C_{i_\nu}-a_{i_\nu}\Id\|_{L^2,\op;g_{i_\nu}}^2
 \leq K_XL<\frac14,
\]
where the last inequality follows from
\eqref{eq:diagonal-scalar-bound} and
\eqref{eq:uniqueness-arithmetic-subsequence}. This contradiction
proves $P\ne\Id_{\mathcal F}$.

Finally, if the diagonal union were dense at even one point
$x$, its inclusion in $\ran P_x$ would force
$P_x=\Id_{\mathcal F_x}$. Parallelism and connectedness would
then give $P=\Id_{\mathcal F}$ everywhere, which is impossible.
\end{proof}

\subsection{Closability and uniqueness}

\begin{proof}[Proof of Theorem~\ref{thm:completion-uniqueness}]
By Theorem~\ref{thm:exact}, both completions are holomorphically
simple. Let $P$ be the parallel projection supplied by
Lemma~\ref{lem:diagonal-parallel}. Its diagonal blocks are
bounded parallel, hence holomorphic, endomorphisms of the two
completions. Simplicity therefore gives
\begin{equation}\label{eq:diagonal-blocks}
 P=\begin{pmatrix}
       a\Id_{\cE^{(1)}}&B^*\\
       B&b\Id_{\cE^{(2)}}
    \end{pmatrix},
 \qquad a,b\in[0,1],
\end{equation}
where $B:\cE^{(1)}\to\cE^{(2)}$ is bounded and parallel.
Both $a$ and $b$ are positive. Indeed, if $a=0$, the
orthogonal projection identity gives
$\|P(u,0)\|^2=\langle P(u,0),(u,0)\rangle=0$ for every
$u$. Hence $\ran P$ is contained in the second summand by the orthogonality of $P$,
contradicting $V_i\subset\ran P$ for a nonzero $E_i$.
The argument for $b$ is identical.

If $B=0$, then $P^2=P$ and $a,b>0$ force $a=b=1$.
This contradicts Proposition~\ref{prop:diagonal-proper}.
Thus $B\ne0$. Comparing blocks in $P^2=P$ yields
\[
 (a+b-1)B=0,\qquad
 B^*B=a(1-a)\Id_{\cE^{(1)}},\qquad
 BB^*=b(1-b)\Id_{\cE^{(2)}}.
\]
It follows that $a+b=1$, $0<a<1$, and $B$ is invertible.
Define
\begin{equation}\label{eq:canonical-comparison}
 T=\frac{1}{a}B,\qquad
 T^*T=\frac{1-a}{a}\Id_{\cE^{(1)}}.
\end{equation}
Then $T$ is a bounded invertible parallel bundle map, so it
is holomorphic. The second component of $PJ_i=J_i$ gives
\[
 BI_i^{(1)}+bI_i^{(2)}=I_i^{(2)},
 \qquad\text{hence}\qquad
 TI_i^{(1)}=I_i^{(2)}.
\]
Equation \eqref{eq:canonical-comparison} gives
$T^*H^{(2)}=cH^{(1)}$ with $c=(1-a)/a>0$.
Any bounded map intertwining all the $I_i^{(a)}$ agrees
with $T$ on a dense subspace of every fiber and is therefore
equal to $T$.

For completeness, define the densely defined operator
\[
 T_{0,x}:\bigcup_i I_i^{(1)}(E_i)_x\longrightarrow\cE_x^{(2)},
 \qquad T_{0,x}(I_i^{(1)}v)=I_i^{(2)}v.
\]
Compatibility of the embeddings makes it well defined.
The block relations above identify $\ran P_x$ with
$\operatorname{graph}T_x$. Since $T_x$ is bounded and its
initial domain is dense, the closure of
$\operatorname{graph}T_{0,x}=\bigcup_i V_{i,x}$ equals
$\operatorname{graph}T_x$. Thus $T_{0,x}$ is closable and
its closure is the everywhere-defined bounded isomorphism
$T_x$, at every point of $X$. This also removes the
almost-everywhere qualification in
\eqref{eq:diagonal-ae-closure}.
\end{proof}

Hence, we get the independence of $(\mathbf{E},H)$ on the choices of subsequences.
\begin{cor}
\label{cor:normalized-uniqueness}
Assume \eqref{eq:exact-condition}. Fix a nonzero layer
$E_{i_0}$, a point $p\in X$, and a positive Hermitian form
$K$ on $(E_{i_0})_p$. If two completions satisfying
\eqref{eq:terminal-data} obey
\begin{equation}\label{eq:common-determinant-normalization}
 \det\bigl(K^{-1}G_{i_0}^{(1)}(p)\bigr)
 =\det\bigl(K^{-1}G_{i_0}^{(2)}(p)\bigr)=1,
\end{equation}
then $G_i^{(1)}=G_i^{(2)}$ on every $E_i$, and the map
$T$ of Theorem~\ref{thm:completion-uniqueness} is unitary.
In particular, two compatible subsequential limits of the
same finite-rank Hermitian--Einstein metrics, normalized by
the condition
\[
 \det\bigl(K^{-1}(j_{i_0,n}^*\widehat H_n)_p\bigr)=1,
 \qquad n\geq i_0,
\]
where $\widehat H_n$ is the chosen positive constant rescaling
of $H_n$, give the same limit metrics and canonically unitarily
isomorphic completions.
\end{cor}
\begin{proof}
The theorem gives $G_i^{(2)}=cG_i^{(1)}$ for one constant
$c>0$. Taking determinants on $(E_{i_0})_p$ gives
$c^{r_{i_0}}=1$, hence $c=1$. For subsequential limits,
the common determinant normalization passes to the limit
on the fixed finite-dimensional fiber.
\end{proof}

\begin{cor}
\label{cor:uniqueness-arithmetic}
Suppose a cofinal subsequence of coprime pairs $(d_i,r_i)$
satisfies
\[
 \liminf_i\Delta_i\log(2r_i)<\varepsilon_X.
\]
Then Theorem~\ref{thm:completion-uniqueness} and
Corollary~\ref{cor:normalized-uniqueness} apply.
For the even-convergent construction $d_i=p_{2i}$,
$r_i=q_{2i}$, they apply for Lebesgue-almost every irrational
$\theta$ on every fixed compact Riemann surface of positive genus.
\end{cor}
\begin{proof}
The proof of Theorem~\ref{thm:main}, case~\ref{item:general},
deduces \eqref{eq:exact-condition} from the stated logarithmic
bound, using $\varepsilon_X=\kappa_X/4$.
The almost-everywhere assertion follows from
Proposition~\ref{prop:parity}.
\end{proof}

\begin{rem}\label{rem:uniqueness-scope}
The comparison above uses the fixed tower and Proposition \ref{prop:scalar}. It does not require the completion
for the sum metric $G_i^{(1)}+G_i^{(2)}$ to be a terminal
subsequential limit. Individual simplicity is used only after
the dense diagonal case has been excluded. The argument gives
no uniqueness assertion outside the arithmetic hypotheses
stated here.

If a sequence of commonly normalized finite-rank metrics is
relatively compact in $C^k$ on every fixed layer, and every
compatible accumulation family defines a completion satisfying
\eqref{eq:terminal-data}, then
Corollary~\ref{cor:normalized-uniqueness} also gives convergence
of the entire sequence in $C^k$ on every fixed layer.
Indeed, any subsequence admits a further diagonal subsequence
with a compatible accumulation family, and all such families
coincide. This last conclusion uses the stated compactness
and completion properties in addition to uniqueness.
\end{rem}

\section{Continued fractions and the parity theorem}\label{sec:arithmetic}
Write $\theta=[a_0;a_1,a_2,\ldots]$, with reduced convergents
$p_n/q_n$ and $p_0/q_0=a_0$.
For $\alpha_{n+1}=[a_{n+1};a_{n+2},\ldots]$, we have the following identities (see \cite[Chapter~I]{Khinchin})
\begin{equation}\label{eq:cf-error}
 q_n^2\left|\theta-\frac{p_n}{q_n}\right|
 =\frac1{\alpha_{n+1}+q_{n-1}/q_n},\qquad
 \frac{q_{n-1}}{q_n}=\frac1{a_n+q_{n-2}/q_{n-1}}.
\end{equation}
We use the first formula for $n\geq0$, with $q_{-1}=0$, and the
second for $n\geq2$.

\subsection{Explicit families of slopes}
\begin{cor}\label{cor:elliptic-families}
For the even-convergent construction on an elliptic curve,
every terminal completion is simple if either
$a_{2i+1}\geq2$ for infinitely many $i$, or
$\liminf_i a_{2i}<\infty$.
In particular, this holds for every irrational number with $\{a_n\}$
bounded, and for every real quadratic irrational.
\end{cor}
\begin{proof}
In the first case, \eqref{eq:cf-error} gives $\Delta_i<1/2$
along an infinite subsequence. In the second, choose an integer
$A$ such that $a_{2i}\leq A$ infinitely often. Then
$q_{2i-1}/q_{2i}>1/(A+1)$ on that subsequence, and
\[
 \Delta_i<\frac{A+1}{A+2}<1.
\]
Theorem~\ref{thm:main} applies. Quadratic irrationals have
eventually periodic continued fractions by Lagrange's theorem.
\end{proof}

\begin{cor}\label{cor:log-digits}
For the even-convergent construction on any fixed curve of
positive genus, every completion satisfying \eqref{eq:terminal-data}
is simple provided
\[
 \limsup_i\frac{a_{2i+1}}{\log(2q_{2i})}>
 \frac1{\varepsilon_X}.
\]
\end{cor}
\begin{proof}
Equation~\eqref{eq:cf-error} gives
$\Delta_i=(a_{2i+1}+\xi_i)^{-1}$ with $0<\xi_i<2$.
Since $\log(2q_{2i})\to\infty$, the displayed condition is equivalent
to $\liminf_i\Delta_i\log(2q_{2i})<\varepsilon_X$.
Theorem~\ref{thm:main} proves the assertion.
\end{proof}

\begin{ex}\label{ex:positive-limit}
Fix $L>1/\varepsilon_X$. Starting with $a_0=0$, choose recursively
\[
 a_{2i+1}=\left\lceil L\log(2q_{2i})\right\rceil,\qquad
 a_{2i+2}=2.
\]
The denominator $q_{2i}$ is determined before $a_{2i+1}$ is chosen.
This defines an irrational slope for which
\[
 \Delta_i\log(2q_{2i})\longrightarrow1/L\in(0,\varepsilon_X).
\]
Thus every completion satisfying \eqref{eq:terminal-data}
is holomorphically simple for this family.
\end{ex}

\subsection{A parity version of Khintchine's theorem}
We now prove the almost-everywhere assertion of
Corollary~\ref{cor:arithmetic}.
For $\theta=[a_0;a_1,a_2,\ldots]\in\R\setminus\Q$, let
\[
  \vartheta_n(\theta)=\frac{p_n(\theta)}{q_n(\theta)}
  =[a_0;a_1,\ldots,a_n],\qquad \vartheta_0(\theta)=a_0,
\]
be its simple continued-fraction convergents, written in lowest terms with
$q_n(\theta)>0$. Set
\[
  \mathfrak d_n(\theta)=q_n(\theta)^2|\theta-\vartheta_n(\theta)|,
  \qquad L_n(\theta)=\mathfrak d_n(\theta)\log(2q_n(\theta)),
\]
where $\log$ denotes the natural logarithm.

\begin{prop}\label{prop:parity}
For Lebesgue-almost every $\theta\in\R\setminus\Q$, both identities
\begin{equation}\label{eq:claim}
  \liminf_{i\to\infty}L_{2i+j}(\theta)=0,
  \qquad
  \liminf_{i\to\infty}\mathfrak d_{2i+j}(\theta)=0
\end{equation}
hold simultaneously for $j=0,1$. In particular, with
$\mu_i=\vartheta_{2i}(\theta)$ and $r_i=q_{2i}(\theta)$, both conditions
\[
  \liminf_{i\to\infty}|\theta-\mu_i|r_i^2\log(2r_i)=0,
  \qquad
  \liminf_{i\to\infty}|\theta-\mu_i|r_i^2=0
\]
define sets of full Lebesgue measure.
\end{prop}

\begin{proof}
Integer translation preserves the denominators and approximation errors,
so it suffices to work on $\mathcal I=(0,1)\setminus\Q$.
The Gauss map
\[
  \mathsf{G}\theta=\frac1\theta-\left\lfloor\frac1\theta\right\rfloor
\]
preserves the probability measure
\[
  d\nu(\theta)=\frac{d\theta}{(1+\theta)\log 2},
\]
which is equivalent to Lebesgue measure. Moreover, $\mathsf{G}$ is mixing with
respect to $\nu$; hence $\mathsf{G}^2$ is ergodic (see \cite[Chapter~4]{IosifescuKraaikamp}).

For every integer $m\ge1$, Khintchine's theorem \cite{Khintchine1924}, applied to
$\psi_m(q)=1/(m q\log(2q))$ for $q\ge3$, implies that
\[
  \left|\theta-\frac pq\right|<\frac1{m q^2\log(2q)}
\]
has infinitely many reduced solutions for almost every $\theta$.
The function $\psi_m$ is decreasing and has divergent sum.
The denominators of these solutions are unbounded. For sufficiently large $q$, the
right-hand side is less than $1/(2q^2)$, so Legendre's theorem \cite[Chapter~I]{Khinchin} makes
each such $p/q$ a convergent. Taking the intersection of these
full-measure sets over $m$ gives
\begin{equation}\label{eq:full}
  \liminf_{n\to\infty}L_n(\theta)=0
  \qquad\text{for $\nu$-almost every $\theta$.}
\end{equation}

Fix $\theta\in\mathcal I$, and write $a=a_1(\theta)$ and $y=\mathsf{G}\theta$.
If $b_n=\vartheta_n(y)=P_n/Q_n$, then
\[
  \theta=\frac1{a+y},\qquad
  \vartheta_{n+1}(\theta)=\frac1{a+b_n}
  =\frac{Q_n}{aQ_n+P_n},\qquad
  q_{n+1}(\theta)=Q_n(a+b_n).
\]
Consequently,
\[
  \mathfrak d_{n+1}(\theta)
  =\frac{a+b_n}{a+y}\,\mathfrak d_n(y).
\]
Since $b_n\to y$ and $Q_n\to\infty$, we obtain
\begin{equation}\label{eq:shift}
  \frac{L_{n+1}(\theta)}{L_n(\mathsf{G}\theta)}
  =\frac{a+b_n}{a+y}
   \frac{\log\bigl(2Q_n(a+b_n)\bigr)}{\log(2Q_n)}
  \longrightarrow1.
\end{equation}
All logarithms are positive with this convention.

For $j=0,1$, define the Borel set
\[
  \mathcal A_j=\left\{\theta\in\mathcal I:
       \liminf_{i\to\infty}L_{2i+j}(\theta)=0\right\}.
\]
Equation~\eqref{eq:shift} yields
\[
  \mathsf{G}^{-1}\mathcal A_0=\mathcal A_1,\qquad \mathsf{G}^{-1}\mathcal A_1=\mathcal A_0,
  \qquad (\mathsf{G}^2)^{-1}\mathcal A_j=\mathcal A_j.
\]
Ergodicity of $\mathsf{G}^2$ gives $\nu(\mathcal A_j)\in\{0,1\}$, while
$\mathsf{G}$-invariance of $\nu$ gives $\nu(\mathcal A_0)=\nu(\mathcal A_1)$.
For every $\theta$, nonnegativity implies
\[
  \liminf_n L_n(\theta)
  =\min\left\{\liminf_i L_{2i}(\theta),
               \liminf_i L_{2i+1}(\theta)\right\}.
\]
Thus \eqref{eq:full} gives $\nu(\mathcal A_0\cup \mathcal A_1)=1$, and hence
$\nu(\mathcal A_0)=\nu(\mathcal A_1)=1$. The logarithmically weighted identities in
\eqref{eq:claim} therefore hold simultaneously on a full-measure set.
Since $\log(2q_n(\theta))\to\infty$, the unweighted identities follow.
\end{proof}

This proves the almost-everywhere assertion in Corollary~\ref{cor:arithmetic}.
\section{Irreducible holonomy and holomorphic endomorphisms}
\label{sec:counterexample}
Let \(X\) be a compact Riemann surface of genus at least two. For every \(\alpha\in\mathbb R\), we construct an infinite-rank Hermitian–Einstein Hilbert bundle $\mathcal{V}_\alpha$ of scalar curvature \(-2\pi i\alpha\omega\,\mathrm{Id}\) whose projective unitary holonomy is irreducible and which admits a non-scalar bounded holomorphic automorphism. Since the Chern curvature of \(\mathcal{V}_\alpha\) is scalar, the induced connection
on \(\operatorname{End}_b(\mathcal{V}_\alpha )\) is flat, with monodromy
\(\operatorname{Ad}\circ\bar\rho\), where \(\bar\rho\) denotes the
projective unitary holonomy of \(\mathcal{V}_\alpha \).
For the finite-rank statement see
\cite[Proposition~1.2.9]{Kobayashi}, and for the flat Banach-bundle
correspondence see \cite[Proposition~A.5]{Daniel2017}.
In a parallel trivialization over the universal cover, a holomorphic
endomorphism is thus an operator-norm holomorphic map \(\Phi\)
satisfying
\[
  \Phi(\gamma z)=U_\gamma\Phi(z)U_\gamma^{-1},
\]
where \(U_\gamma\) is any unitary lift of \(\bar\rho(\gamma)\).
This condition is independent of the lift. Hence the non-scalar
holomorphic automorphism constructed below descends for every
realization of the same projective holonomy on \(X\), and none of
these realizations is holomorphically simple.

The key difference between finite rank case and infinite rank case is about the statement: holomorphic implies parallel. For finite-rank Hermitian--Einstein bundles, the Bochner argument
makes holomorphic endomorphisms parallel
\cite[Proposition~4.1.7]{Kobayashi}. The same argument cannot be
applied to all of $\mathcal B(\cH)$ with the Hilbert--Schmidt
inner product: a bounded operator need not be Hilbert--Schmidt.
Proposition~\ref{prop:parallel} obtains parallelism from the
finite layers, whereas Proposition~\ref{prop:elliptic-parallel}
uses the universal covering of an elliptic curve. We now show
why an additional argument is necessary in higher genus.

\begin{thm}\label{thm:counterexample}
Let $X$ be a compact Riemann surface of genus at least two,
with $\int_X\omega=1$. For every $\alpha\in\R$ there is a
Hermitian holomorphic Hilbert bundle
$(\mathcal V_\alpha,H_\alpha,D_\alpha)$ of infinite rank such that
\begin{equation}\label{eq:counterexample-curvature}
 F_{D_\alpha}=-2\pi\ii\alpha\omega\Id,
\end{equation}
its projective unitary holonomy is irreducible, and
$\mathcal V_\alpha$ has a nonparallel holomorphic automorphism.
Both the automorphism and its inverse are bounded and
holomorphic in operator norm. The holonomy multiplier is
$m_\alpha$ from \eqref{eq:projective-multiplier}, and the
representation of the central extension of class
$\alpha\bmod\Z$ in Proposition~\ref{prop:central-extension}
is irreducible. In particular, \(\mathcal V_\alpha\) is not holomorphically simple, although its projective unitary holonomy is irreducible.
\end{thm}
\begin{proof}
Uniformize $X=\HH/\Gamma$, where $\Gamma$ is a torsion-free
cocompact Fuchsian group. Choose a nontrivial maximal cyclic
subgroup $K=\langle a\rangle$. It is malnormal \cite[Example~7]{HarpeWeber}:
\begin{equation}\label{eq:malnormal}
 K\cap\gamma K\gamma^{-1}=\{1\}\quad(\gamma\notin K).
\end{equation}
For completeness, a nontrivial element in the intersection
would force the axes of $a$ and $\gamma a\gamma^{-1}$ to agree.
The stabilizer of this axis in $\Gamma$ is cyclic: an element
interchanging its endpoints is an elliptic involution and is
excluded by torsion-freeness, while the translations along the
axis form a discrete subgroup of $\R$. Maximality of $K$ then
forces $\gamma\in K$. See also \cite[Theorem 2.4.3]{Katok1992}.

Use the cocycle $\nu$ in \eqref{eq:integral-cocycle} to form the discrete
integer central extension
\begin{equation}\label{eq:integer-extension}
 \widehat\Gamma=\Z\times\Gamma \text{ as a set, and }
 (k,\gamma)(l,\delta)
    =(k+l+\nu(\gamma,\delta),\gamma\delta).
\end{equation}
Let $c$ denote $(1,1_{\Gamma})$ and $\widehat K$ be the inverse image of $K$.
Since \(K=\langle a\rangle\) is infinite cyclic, any lift
\(\widehat a\) of \(a\) defines a splitting of
\(\widehat K\to K\) by \(a^n\mapsto\widehat a^{\,n}\).
As the kernel \(\langle c\rangle\) is central, we obtain
\[
  \widehat K=\langle c\rangle\times\langle\widehat a\rangle
  \cong\mathbb Z^2.
\]
There is therefore a unitary character $\chi_{\alpha}:\widehat{K}\rightarrow U(1)$
\[
 \chi_\alpha(c)=e^{-2\pi\ii\alpha},\qquad
 \chi_\alpha(\widehat a)=1.
\]
Consider the induced unitary representation
\begin{equation}\label{eq:induced-representation}
 \rho_\alpha=\operatorname{Ind}_{\widehat K}^{\widehat\Gamma}
                       \chi_\alpha
 \quad\text{on}\quad \cH\simeq\ell^2(\Gamma/K).
\end{equation}
One concrete model consists of functions $\xi$ on
$\widehat\Gamma$ satisfying
$\xi(gh)=\chi_\alpha(h)^{-1}\xi(g)$ for $h\in\widehat K$,
with square-summable values on the right cosets, and action
$(\rho_\alpha(s)\xi)(g)=\xi(s^{-1}g)$.
After choosing coset representatives, the standard basis
vectors $e_{\eta K}$ are permuted up to factors in $U(1)$.
In particular, $\rho_\alpha(h)e_K=\chi_\alpha(h)e_K$
for $h\in\widehat K$, and
$\rho_\alpha(c)=e^{-2\pi\ii\alpha}\Id$.
The index $[\Gamma:K]$ is infinite: a finite-index cyclic
subgroup would give a compact finite cover of $X$ with cyclic
fundamental group, contrary to the genus formula for covers.
Thus $\cH$ is infinite-dimensional.

We verify irreducibility directly. Let $T$ be a bounded operator commuting with $\rho_\alpha$, and write \[
  Te_K=\sum_{x\in\Gamma/K} b_x e_x.
\]
The group $K$ acts on $\Gamma/K$ by left multiplication,
$k\cdot(\eta K)=(k\eta)K$. For $k\in K$, choose a lift
$\widehat k\in\widehat K$. Then $\rho_\alpha(\widehat k)e_x$ is a
unit-modulus multiple of $e_{kx}$. On the other hand,
\[
  \rho_\alpha(\widehat k)Te_K
  =T\rho_\alpha(\widehat k)e_K
  =\chi_\alpha(\widehat k)Te_K.
\]
Comparing the absolute values of the coefficients of $e_{kx}$ gives
$|b_x|=|b_{kx}|$. Thus $|b_x|$ is constant on each $K$-orbit.

For $x=\eta K$, the stabilizer of $x$ in $K$ is
$K\cap\eta K\eta^{-1}$. If $\eta\notin K$, this stabilizer is
trivial by \eqref{eq:malnormal}, so the orbit of $x$ is infinite.
Since $\sum_{x\in\Gamma/K}|b_x|^2<\infty$, the coefficients on
every such orbit must vanish. Hence $Te_K=b_K e_K$. Every basis
vector is a unit-modulus multiple of a translate of $e_K$, so
commutation with $\rho_\alpha$ gives $Te_x=b_K e_x$ for every
$x\in\Gamma/K$. Thus $T=b_K\Id$, and $\rho_\alpha$ is irreducible.

Put \(U_\gamma=\rho_\alpha(0,\gamma)\). Since
\((0,\gamma)(0,\delta)=c^{\nu(\gamma,\delta)}(0,\gamma\delta)\)
and \(\rho_\alpha(c)=e^{-2\pi i\alpha}\Id\), we obtain
\[
  U_\gamma U_\delta
  =e^{-2\pi i\alpha\nu(\gamma,\delta)}U_{\gamma\delta}
  =m_\alpha(\gamma,\delta)U_{\gamma\delta},
\]
where \(m_\alpha\) is the multiplier defined in
\eqref{eq:projective-multiplier}. 
These operators are projectively irreducible, since the
additional central operators are scalars. Apply the converse
part of Proposition~\ref{prop:multiplier} to obtain
\begin{equation}\label{eq:counterexample-bundle}
 \mathcal V_\alpha=(\HH\times\cH)/\Gamma,\qquad
 j_\gamma(z)=e^{\alpha\lambda_\gamma(z)}U_\gamma,
 \qquad H_\alpha(z)=h(z)^\alpha\Id.
\end{equation}
This proves \eqref{eq:counterexample-curvature} and identifies
the multiplier and the irreducible central-extension
representation. Next, we need to show that there exists nonparallel holomorphic automorphism of $\mathcal{V}_{\alpha}.$

In the upper half plane model $\mathbb{H}$, conjugating the uniformization if necessary, one can write
$a(z)=e^\ell z$ with $\ell>0$ for $z\in\mathbb{H}$. For the logarithm on $\HH$
with $0<\operatorname{Im}\Log z<\pi$, define
\begin{equation}\label{eq:annulus-function}
 f(z)=\exp\left(\frac{2\pi\ii}{\ell}\Log z\right).
\end{equation}
It is a nonconstant $K$-invariant holomorphic function and
\begin{equation}\label{eq:annulus-bounds}
 e^{-2\pi^2/\ell}<|f(z)|<1.
\end{equation}
Define diagonal operators by
\begin{equation}\label{eq:diagonal-endomorphism}
 \Phi(z)e_{\eta K}=f(\eta^{-1}z)e_{\eta K}.
\end{equation}
The formula is independent of the representative $\eta$, since
$f$ is $K$-invariant. Equation~\eqref{eq:annulus-bounds} gives
\[
 \|\Phi(z)\|_{\op}\leq1,\qquad
 \|\Phi(z)^{-1}\|_{\op}\leq e^{2\pi^2/\ell}.
\]
To check operator-norm holomorphicity, take a closed disk
$\overline{B(z_0,R)}\subset\HH$. All diagonal entries are
holomorphic and bounded by one on this disk. Cauchy's estimate
bounds their $n$th Taylor coefficients uniformly by $R^{-n}$.
The diagonal Taylor coefficients are therefore bounded
operators, and their series converges in operator norm on
$B(z_0,R)$. The same argument, with the second uniform bound,
applies to $\Phi^{-1}$.

Since $U_\gamma$ permutes the basis by
$\eta K\mapsto\gamma\eta K$ up to phases, those phases
cancel under conjugation. Evaluating on $e_{\eta K}$ gives
\[
 U_\gamma\Phi(z)U_\gamma^{-1}e_{\eta K}
   =f(\eta^{-1}\gamma z)e_{\eta K}
   =\Phi(\gamma z)e_{\eta K}.
\]
Thus \eqref{eq:endomorphism-equivariance} holds, and $\Phi$
descends to a holomorphic automorphism of $\mathcal V_\alpha$.
The $e_K$ diagonal entry is $f(z)$, so $\Phi$ is not constant.
The induced connection on endomorphisms is $d$; hence this
automorphism is not parallel and cannot be a constant scalar.
\end{proof}

The same construction gives an injective algebra homomorphism
\[
 H^\infty(\HH/K)\lhook\joinrel\longrightarrow
 H^0\bigl(X,\End_b\mathcal V_\alpha\bigr),
 \qquad f\longmapsto\operatorname{diag}_{\eta K}
                                      f(\eta^{-1}z),
\]
where $H^\infty$ denotes bounded holomorphic functions.
In contrast, Proposition~\ref{prop:commutant} gives only scalar
parallel endomorphisms. This is a counterexample to deducing
holomorphic simplicity from irreducibility alone, including
at irrational slope. It does not contradict our results for
terminal completions. Indeed, if $\mathcal V_\alpha$ admitted
a fiberwise dense tower of holomorphic finite-rank subbundles
with $\liminf_i r_i(\alpha-\mu_i)=0$, the energy and
integration-by-parts proof of Proposition~\ref{prop:parallel}
would make this automorphism parallel. On an elliptic curve the obstruction is absent:
Proposition~\ref{prop:elliptic-parallel} proves that irreducible
projective unitary holonomy does imply holomorphic simplicity.

\bibliographystyle{amsalpha}
\bibliography{bibfile}
\end{document}